\PassOptionsToPackage{svgnames,dvipsnames}{xcolor}
\documentclass{article}
\usepackage{icomp2026_conference,times}

\usepackage{amsmath,amssymb,amsfonts,amsthm,mathtools}
\usepackage{microtype}
\usepackage{booktabs,array}
\newcolumntype{P}[1]{>{\raggedright\arraybackslash}p{#1}}
\usepackage{graphicx}
\usepackage{xcolor}
\usepackage{float}
\usepackage{enumitem}
\usepackage{needspace}
\usepackage{url}
\usepackage[colorlinks=true,linkcolor=blue,citecolor=blue,urlcolor=blue]{hyperref}
\usepackage[framemethod=TikZ]{mdframed}

\setlist{leftmargin=*,itemsep=1pt,topsep=1pt}
\allowdisplaybreaks

\newtheorem{definition}{Definition}[section]
\newtheorem{assumption}[definition]{Assumption}
\newtheorem{lemma}[definition]{Lemma}
\newtheorem{proposition}[definition]{Proposition}
\newtheorem{theorem}[definition]{Theorem}
\newtheorem{corollary}[definition]{Corollary}
\newtheorem{remark}[definition]{Remark}

\mdfdefinestyle{defbox}{linecolor=ForestGreen!65!black,backgroundcolor=ForestGreen!4,linewidth=0.8pt,roundcorner=4pt,innertopmargin=5pt,innerbottommargin=5pt,innerleftmargin=7pt,innerrightmargin=7pt,skipabove=5pt,skipbelow=5pt}
\mdfdefinestyle{assbox}{linecolor=DarkOrange!75!black,backgroundcolor=DarkOrange!5,linewidth=0.8pt,roundcorner=4pt,innertopmargin=5pt,innerbottommargin=5pt,innerleftmargin=7pt,innerrightmargin=7pt,skipabove=5pt,skipbelow=5pt}
\mdfdefinestyle{thmbox}{linecolor=RoyalBlue!75!black,backgroundcolor=RoyalBlue!4,linewidth=0.9pt,roundcorner=4pt,innertopmargin=5pt,innerbottommargin=5pt,innerleftmargin=7pt,innerrightmargin=7pt,skipabove=5pt,skipbelow=5pt}
\mdfdefinestyle{lembox}{linecolor=SteelBlue!70!black,backgroundcolor=SteelBlue!4,linewidth=0.8pt,roundcorner=4pt,innertopmargin=5pt,innerbottommargin=5pt,innerleftmargin=7pt,innerrightmargin=7pt,skipabove=5pt,skipbelow=5pt}
\mdfdefinestyle{corbox}{linecolor=Teal!75!black,backgroundcolor=Teal!4,linewidth=0.8pt,roundcorner=4pt,innertopmargin=5pt,innerbottommargin=5pt,innerleftmargin=7pt,innerrightmargin=7pt,skipabove=5pt,skipbelow=5pt}
\mdfdefinestyle{rembox}{linecolor=Gray!75!black,backgroundcolor=Gray!5,linewidth=0.6pt,roundcorner=4pt,innertopmargin=4pt,innerbottommargin=4pt,innerleftmargin=7pt,innerrightmargin=7pt,skipabove=5pt,skipbelow=5pt}
\surroundwithmdframed[style=defbox]{definition}
\surroundwithmdframed[style=assbox]{assumption}
\surroundwithmdframed[style=lembox]{lemma}
\surroundwithmdframed[style=lembox]{proposition}
\surroundwithmdframed[style=thmbox,nobreak=true]{theorem}
\surroundwithmdframed[style=corbox,nobreak=true]{corollary}
\surroundwithmdframed[style=rembox]{remark}

\newcounter{algorithm}
\mdfdefinestyle{algbox}{linecolor=MidnightBlue!80!black,backgroundcolor=MidnightBlue!3,linewidth=0.9pt,roundcorner=5pt,innertopmargin=5pt,innerbottommargin=5pt,innerleftmargin=8pt,innerrightmargin=8pt,skipabove=6pt,skipbelow=6pt}
\newenvironment{algorithmblock}[1]{%
  \refstepcounter{algorithm}%
  \begin{mdframed}[style=algbox]%
  \noindent\textbf{Algorithm~\thealgorithm. #1}\par\smallskip
}{%
  \end{mdframed}%
}

\newcommand{\R}{\mathbb{R}}

\newcommand{\norm}[1]{\left\lVert #1 \right\rVert}
\newcommand{\ip}[2]{\left\langle #1,#2 \right\rangle}
\newcommand{\eps}{\varepsilon}
\newcommand{\argmin}{\operatorname*{arg\,min}}
\newcommand{\Df}{\mathrm{D}}
\newcommand{\AHGS}{\mathrm{AHGS}}

\title{Regime-Adaptive Tensor Methods under\\Gradient-Dependent Higher-Order Smoothness}
\icompfinalcopy
\author{%
Ewsey Obzherin\textsuperscript{1,2}\qquad
Alexander Gasnikov\textsuperscript{1,3}\qquad
Dmitry Kamzolov\textsuperscript{4}\\[4pt]
{\normalfont\small\textsuperscript{1}Moscow Independent Research Institute of Artificial Intelligence}\\[1pt]
{\normalfont\small\textsuperscript{2}FusionBrain Lab\qquad
\textsuperscript{3}Innopolis University\qquad
\textsuperscript{4}Independent Researcher}}
\hypersetup{pdftitle={Regime-Adaptive Tensor Methods under Gradient-Dependent Higher-Order Smoothness},
pdfauthor={Ewsey Obzherin, Alexander Gasnikov, Dmitry Kamzolov},
pdfkeywords={tensor methods, generalized smoothness, nonconvex optimization, cubic regularization}}
\date{}

\begin{document}
\maketitle
\raggedbottom
\lhead{Presented at ICOMP 2026}

\begin{abstract}
We consider regularized tensor methods for minimizing a smooth function bounded below. We assume that the variation of the derivative of order $p$ along a segment is controlled by a coefficient that depends on the gradient norm at its starting point. The Tensor-Adaptive Regime Method (TARA) uses this coefficient to regularize the Taylor model, recovering a gradient step at $p=1$ and cubic Newton at $p=2$. When the gradient-dependent term dominates, we obtain an $O(\varepsilon^{-(p+1-\alpha)/p})$ stationarity bound, where $\alpha$ is the exponent of the gradient norm. For affine dependence this gives $O(\varepsilon^{-1})$ at every order. When the constant term dominates, we recover the classical $O(\varepsilon^{-(p+1)/p})$ bound. We bound the number of returns to the first regime and the total number of iterates above any positive gradient tolerance. In particular, the gradient norms converge to zero. For convex objectives with bounded initial level sets we prove an $O(N^{-p})$ objective gap after $N$ steps. For strongly convex objectives, exact steps with $p\ge2$ eventually satisfy a model stability condition and attain local order at least $p$ in gradient norm. We extend the regime analysis to H\"older continuous derivatives of order $p$. Explicit families of smooth functions attain the affine far and classical near exponents for exact steps. Numerical experiments illustrate both regimes and the effect of adaptive regularization.
\end{abstract}

\section{Introduction}

A global Lipschitz bound on the highest derivative can overregularize tensor steps long after the iterates leave a region of high curvature. Generalized $(L_0,L_1)$-smoothness addresses this problem for gradient methods by tying the local coefficient to the gradient norm. We study the same principle at arbitrary order.

For an integer $p\ge1$, the variation of $\Df^pf$ along a segment anchored at $x$ is controlled by
\[
  L_p(x):=M_{p,0}+M_{p,1}\norm{\nabla f(x)}^\alpha,
  \qquad \alpha\in[0,1].
\]
The Tensor-Adaptive Regime Method (TARA) regularizes the $p$-th order Taylor model by $\kappa L_p(x_k)\|s\|^{p+1}/(p+1)!$ with $\kappa>1$. It contains a state-dependent gradient step at $p=1$ and gradient-dependent cubic Newton at $p=2$. Both regimes use the same derivatives through order $p$ at each base point.

\paragraph{Mechanism.}
The accepted-step interface gives
\[
 f(x_k)-f(x_{k+1})
 \gtrsim L_k^{-1/p}\gamma_{k+1}^{(p+1)/p},
 \qquad L_k:=L_p(x_k),\quad \gamma_k:=\norm{\nabla f(x_k)}.
\]
Assume $M_{p,1}>0$ and $\alpha>0$. In the far regime $L_k\simeq M_{p,1}\gamma_k^\alpha$, so the decrease contains
\[
  \gamma_{k+1}^{(p+1-\alpha)/p}
  \left(\frac{\gamma_{k+1}}{\gamma_k}\right)^{\alpha/p}.
\]
The product of these ratios telescopes on a far block, giving the exponent $(p+1-\alpha)/p$. For $\alpha=1$ it equals $1$ for every $p$. In the near regime $L_k\le2M_{p,0}$ and the classical exponent $(p+1)/p$ is recovered. Each exit from the near regime costs a fixed positive amount of the finite budget $\sum_k\|x_{k+1}-x_k\|^{p+1}$, so only finitely many exits are possible.

\paragraph{Convex phases.}
For convex functions with bounded initial level sets and an attained minimum, we convert the same one-step inequality into a global $O(N^{-p})$ value bound and linear contraction on uninterrupted far blocks. Under $\mu$-strong convexity, the gradient domination inequality additionally makes every uninterrupted near block linearly contractive. For exact tensor steps with $p\ge2$ under strong convexity, a standard local model-stability condition yields
\[
  \gamma_{k+1}\le C\,\gamma_k^p,
\]
recovering quadratic convergence for cubic Newton and exposing the full order-$p$ local phase.

\paragraph{Contributions.}
\begin{itemize}
  \item We formulate anchored higher-order generalized smoothness, prove the Taylor remainders and exact-step interface, and extend the mechanism to H\"older $p$-th derivatives.
  \item We give an explicit global $\varepsilon$-stationarity bound and establish sharper far and near estimates, finite near-to-far switching, and eventual permanent residence in the near regime.
  \item We prove convex $O(N^{-p})$ fallback and far-linear bounds, plus strongly convex near-linear and local order-$p$ consequences.
  \item We construct smooth bounded-below far and near corridor families attaining the exponents $1$ and $(p+1)/p$, respectively.
  \item Numerical tests illustrate smooth and H\"older phase exponents, geometric convex contraction, and local tensor order. Certified high-dimensional and stress-test experiments measure practical overregularization.
\end{itemize}

\section{Related work}

Cubic regularization was introduced in~\cite{nesterov2006cubic} as a globally convergent Newton-type method under Lipschitz Hessian assumptions and further developed in adaptive regularization frameworks~\cite{cartis2011regularization}. High-order regularized tensor methods and their accelerated variants are developed across~\cite{baes2009estimate,nesterov2018lectures,nesterov2021implementable,monteiro2013accelerated,doikov2020convex,doikov2022local,doikov2020dynamic,doikov2024gradient,doikov2024super}. Related developments address oracle-complexity separation, inexact tensor information, acceleration, and implementability of higher-order schemes~\cite{kamzolov2020optimal,agafonov2024inexact,gasnikov2021accelerated,kamzolov2023exploiting}. Survey-style overviews and recent high-order developments further emphasize the role of tensor methods in convex and nonconvex optimization~\cite{danilova2022recent,kamzolov2023exploiting,kamzolov2026accelerated,kamzolov2025optami}. These analyses typically assume a constant Lipschitz parameter for the $p$-th derivative.

Gradient-dependent smoothness of the $(L_0,L_1)$ type was introduced in the analysis of clipping and normalization~\cite{zhang2020why} and sharpened in subsequent clipping analyses~\cite{zhang2020improved}. Broader generalized-smooth classes were studied in~\cite{chen2023generalizedsmooth}. Recent works analyze normalized, clipped, Polyak, adaptive, and accelerated gradient methods under generalized smoothness~\cite{gorbunov2025methods,lobanov2024linear,vankov2025optimizing}. In particular, Accelerated GRAAL adapts geometrically to local curvature without line search and obtains near-optimal convex guarantees under both $L$- and $(L_0,L_1)$-smoothness~\cite{borodich2026graal}. Stochastic, biased-oracle, zero-order, and overparameterized extensions appear in~\cite{lobanov2025power,lobanov2026avoiding}. A complementary stochastic generalized-Lipschitz model permits gradients that grow affinely with the optimality gap. Clipped AdamW then improves over SGD and AdaGrad guarantees and extends to generalized smoothness and structured preconditioners~\cite{kovalev2026stochastic}. Trust-region extensions beyond Lipschitz smoothness have also been studied~\cite{xie2024trust}.

At $p=2$ and $\alpha=1$, the tensor analysis recovers the cubic far and near exponents. Gradient-normalized smoothness for approximate Hessians gives universal rates for several Newton-type methods~\cite{semenov2026gradientnormalized}. Here we study tensor steps of arbitrary order. The analysis applies to exact and approximate steps satisfying Assumption~\ref{ass:interface}. For certified backtracking we derive the corresponding decrease and switching bounds directly in Appendix~\ref{app:interface}. The proofs use the tensor model directly and require no cubic-specific duality.

\section{Setup and anchored higher-order smoothness}

We consider
\[
  \min_{x\in\R^d} f(x),
\]
where $f:\R^d\to\R$ is $p$ times continuously differentiable for an integer $p\ge1$. Write $f^\star=\inf_x f(x)$. For a symmetric multilinear form $A$, $\norm{A}$ denotes the induced Euclidean operator norm. We write
\[
  T_p(x;s):=f(x)+\sum_{i=1}^p\frac{1}{i!}\Df^if(x)[s]^i.
\]

\begin{definition}[Anchored higher-order generalized smoothness]
\label{def:ahgs}
For $\alpha=0$ we set $t^0=1$ also at $t=0$. Fix $p\ge1$, $M_{p,0}>0$, $M_{p,1}\ge0$, and $\alpha\in[0,1]$. We say that $f$ satisfies $\AHGS(p,M_{p,0},M_{p,1},\alpha)$ if for all $x,s\in\R^d$ and all $\tau\in[0,1]$,
\begin{equation}
  \label{eq:ahgs}
  \norm{\Df^pf(x+\tau s)-\Df^pf(x)}
  \le
  \tau L_p(x)\norm{s},
  \qquad
  L_p(x):=M_{p,0}+M_{p,1}\norm{\nabla f(x)}^\alpha.
\end{equation}
\end{definition}

For the accepted-step bounds it suffices to impose \eqref{eq:ahgs} on each accepted segment $x_k+\tau h_k$ (Appendix~\ref{app:more-examples}). To guarantee termination of backtracking we impose it also on trial segments.

\begin{remark}[Endpoint and degenerate cases]
The condition is a common envelope for several familiar smoothness models. If $M_{p,1}=0$, it reduces to the classical Lipschitz $p$-th derivative model with constant $M_{p,0}$. If $p=1$ and $\alpha=1$, it is a base-point version of $(L_0,L_1)$-gradient smoothness. If $p=2$ and $\alpha=1$, it is the gradient-dependent Hessian smoothness condition that yields cubic far/near regimes. If $\alpha=0$, then $L_p(x)=M_{p,0}+M_{p,1}$ is constant and the regime split degenerates to the classical tensor setting.
\end{remark}

\begin{proposition}[Separable exponential on monotone segments]
\label{prop:main-example}
Let
\[
  f_d(x)=\sum_{i=1}^d \left(e^{x_i}-x_i-1\right).
\]
Fix a base point $x\in\R_+^d$ and consider any segment $x+\tau s$, $\tau\in[0,1]$, that stays coordinatewise between $0$ and $x$. Then for every $p\ge1$,
\[
  \norm{\Df^p f_d(x+\tau s)-\Df^p f_d(x)}
  \le \tau\bigl(1+\norm{\nabla f_d(x)}\bigr)\norm{s}.
\]
Thus the model satisfies the anchored affine condition on the monotone positive tube with $M_{p,0}=1$, $M_{p,1}=1$, and $\alpha=1$.
\end{proposition}

This example is local to the specified segments. Appendix~\ref{app:more-examples} treats anisotropic exponentials, exponential ridges and polynomial models.

\begin{lemma}[Anchored Taylor remainders]
\label{lem:taylor}
For any $x,s$ satisfying \eqref{eq:ahgs} for $0\le\tau\le1$,
\begin{equation}
  \label{eq:function-rem}
  |f(x+s)-T_p(x;s)|
  \le \frac{L_p(x)}{(p+1)!}\norm{s}^{p+1},
\end{equation}
\begin{equation}
  \label{eq:gradient-rem}
  \norm{\nabla f(x+s)-\nabla_sT_p(x;s)}
  \le \frac{L_p(x)}{p!}\norm{s}^{p}.
\end{equation}
\end{lemma}

Appendix~\ref{app:taylor} proves both bounds with the coefficient fixed at the base point.

\section{Regularized tensor steps}

Given $x_k$, define
\[
  L_k:=L_p(x_k),\qquad \gamma_k:=\norm{\nabla f(x_k)}.
\]
The regularized tensor model with coefficient $\sigma_k>0$ is
\begin{equation}
  \label{eq:tensor-model}
  \Omega_k(h):=T_p(x_k;h)+\frac{\sigma_k}{(p+1)!}\norm{h}^{p+1}.
\end{equation}
A canonical choice is $\sigma_k=\kappa L_k$ with $\kappa>1$.

Algorithm~\ref{alg:tara} uses the gradient norm to update the regularization coefficient at each iteration. For $p=1$ the exact step is $-g_k/(\kappa L_k)$ with $g_k=\nabla f(x_k)$. For $p=2$ it is a cubic-regularized Newton step.

\begin{algorithmblock}{Tensor-Adaptive Regime Method (TARA)}
\label{alg:tara}
\textbf{Inputs} \quad $p\ge1$, $x_0\in\R^d$, $M_{p,0}>0$, $M_{p,1}\ge0$, $\alpha\in[0,1]$, $\kappa>1$, $\varepsilon>0$.

\textbf{For} $k=0,1,2,\ldots$ \textbf{do}
\begin{enumerate}[leftmargin=1.5em,itemsep=1pt,topsep=2pt]
  \item Compute $g_k=\nabla f(x_k)$ and the anchored coefficient
  \[
    L_k=M_{p,0}+M_{p,1}\norm{g_k}^{\alpha}.
  \]
  \item If $\norm{g_k}\le\varepsilon$, return $x_k$.
  \item Form the regularized $p$-th order Taylor model
  \[
    \Omega_k(h)=T_p(x_k;h)+\frac{\kappa L_k}{(p+1)!}\norm{h}^{p+1}.
  \]
  \item Compute an accepted step. In the exact version,
  \[
    h_k\in\argmin_{h\in\mathbb R^d}\Omega_k(h).
  \]
  \item Set $x_{k+1}=x_k+h_k$.

\end{enumerate}
\textbf{Output} \quad The first iterate satisfying the stationarity test.
\end{algorithmblock}

Global minimization of the subproblem is an oracle idealization for general $p$. We analyze accepted steps through the following two inequalities, which can also be certified for approximate solutions.

\begin{assumption}[Regular tensor-step interface]
\label{ass:interface}
There exist constants $a_p,b_p>0$ such that each accepted step $h_k$, with $x_{k+1}=x_k+h_k$ and $r_k=\norm{h_k}$, satisfies
\begin{equation}
  \label{eq:interface-main}
  f(x_k)-f(x_{k+1})\ge a_pL_kr_k^{p+1},
  \qquad
  \gamma_{k+1}\le b_pL_kr_k^p.
\end{equation}
\end{assumption}

Unless otherwise specified, we assume \eqref{eq:interface-main} throughout. For infinite sequences we set the stopping tolerance to zero and extend a stationary iterate by zero steps. Appendix~\ref{app:robust} treats perturbations.

For certified backtracking, initialize $\widehat L=M_{p,0}$ at each iteration. Compute an exact trial step with $\sigma_k=\kappa\widehat L$ and multiply $\widehat L$ by $\beta>1$ on rejection. Accept when both \eqref{eq:function-rem} and \eqref{eq:gradient-rem} hold with $\widehat L$ in place of $L_k$. Under AHGS on trial segments the first trial at or above $L_k$ must pass, so $\widehat L<\beta L_k$ at acceptance. Appendix~\ref{app:interface} gives the resulting bounds. The value-only test in Appendix~\ref{app:numerics-extra} is a separate diagnostic.

\Needspace{8\baselineskip}
\begin{proposition}[Exact overregularized tensor step]
\label{prop:exact-tensor}
Let $\kappa>1$, $\sigma_k=\kappa L_k$, and let $h_k$ be a global minimizer of \eqref{eq:tensor-model}. If \eqref{eq:ahgs} holds on this step, then \eqref{eq:interface-main} holds with
\begin{equation}
  \label{eq:apbp}
  a_p=\frac{\kappa-1}{(p+1)!},
  \qquad
  b_p=\frac{\kappa+1}{p!}.
\end{equation}

\end{proposition}

\Needspace{7\baselineskip}
\begin{theorem}[One-step decrease through the next gradient]
\label{thm:one-step}
Under Assumption~\ref{ass:interface}, every accepted step satisfies
\begin{equation}
  \label{eq:one-step}
  f(x_k)-f(x_{k+1})
  \ge c_pL_k^{-1/p}\gamma_{k+1}^{(p+1)/p},
  \qquad
  c_p:=a_pb_p^{-(p+1)/p}.
\end{equation}
\end{theorem}

Eliminating $r_k$ from \eqref{eq:interface-main} proves the claim (Appendix~\ref{app:interface}). For exact steps,
\[
  c_p(\kappa)=\frac{\kappa-1}{(p+1)!}\left(\frac{p!}{\kappa+1}\right)^{(p+1)/p},
  \qquad
  \frac{d}{d\kappa}\log c_p(\kappa)=\frac{2p+1-\kappa}{p(\kappa^2-1)}.
\]
Thus $\kappa_\star=2p+1$ maximizes this bound over $\kappa>1$. Appendix~\ref{app:endpoints} also treats $\kappa=1$ for $p=1,2$.

\section{Regime geometry and switching notation}
\label{sec:switching-geometry}

Throughout the regime analysis we assume $M_{p,1}>0$ and $\alpha>0$. Define the threshold
\begin{equation}
  \label{eq:threshold-main}
  \tau_p:=\left(\frac{M_{p,0}}{M_{p,1}}\right)^{1/\alpha}.
\end{equation}
Iteration $k$ is called \emph{far} if $\gamma_k>\tau_p$ and \emph{near} if $\gamma_k\le\tau_p$. Thus
\begin{equation}
  \label{eq:LfarLnear}
  \text{far: } L_k\le 2M_{p,1}\gamma_k^\alpha,
  \qquad
  \text{near: } L_k\le 2M_{p,0}.
\end{equation}
At equality both coefficient bounds hold, and we count the iterate as near.

\begin{definition}[Blocks and exits]
A \emph{far block} is a maximal interval of consecutive far indices, possibly infinite. A \emph{near block} is defined analogously. A bound on $N$ steps applies to any indicated subinterval of a block. The set of near-to-far exits is
\begin{equation}
  \label{eq:Sout-main}
  S_{\rm out}:=\{k\ge0:\gamma_k\le\tau_p,\ \gamma_{k+1}>\tau_p\}.
\end{equation}
\end{definition}

The logic of switching is based on two facts. First, the whole process has a finite step budget. Second, a near-to-far exit consumes a fixed positive amount of this budget.

\begin{lemma}[Global step budget]
\label{lem:step-budget}
Assume $f^\star>-\infty$. Under Assumption~\ref{ass:interface},
\begin{equation}
  \label{eq:step-budget}
  \sum_{k=0}^\infty r_k^{p+1}
  \le
  \frac{f(x_0)-f^\star}{a_pM_{p,0}}.
\end{equation}
\end{lemma}

Indeed, $L_k\ge M_{p,0}$ and the first inequality in \eqref{eq:interface-main} telescopes.

\Needspace{8\baselineskip}
\begin{lemma}[Cost of one near-to-far exit]
\label{lem:exit-cost}
If $k\in S_{\rm out}$, then
\begin{equation}
  \label{eq:exit-cost}
  r_k^{p+1}>
  \left(\frac{\tau_p}{2b_pM_{p,0}}\right)^{(p+1)/p}.
\end{equation}
\end{lemma}

Indeed, at such an exit $\tau_p<\gamma_{k+1}\le b_pL_kr_k^p\le 2b_pM_{p,0}r_k^p$ by \eqref{eq:interface-main}.

\section{Nonconvex far/near stationarity}
\label{sec:nonconvex}

We count accepted steps. Appendix~\ref{app:detailed-far-proof} bounds the total number of indices $i\ge1$ with $\gamma_i>\eps$ for every $\eps>0$, even across regime changes. In particular, if $f^\star>-\infty$, then $\gamma_k\to0$ without a level-set gradient bound.

\paragraph{Explicit global complexity.}
Assume $f^\star>-\infty$ and
$G_0:=\sup_{f(x)\le f(x_0)}\norm{\nabla f(x)}<\infty$. Put
$\bar L_0:=M_{p,0}+M_{p,1}G_0^\alpha$ and
$T_\varepsilon:=\inf\{j\ge0:\gamma_j\le\varepsilon\}$, with
$\inf\varnothing=\infty$. If $\gamma_0>\varepsilon$,
\begin{equation}
  \label{eq:global-stationarity-main}
  T_\varepsilon
  \le
  1+\left\lfloor
  \frac{\bar L_0^{1/p}(f(x_0)-f^\star)}
       {c_p\varepsilon^{(p+1)/p}}
  \right\rfloor .
\end{equation}
The phase estimates below replace
$\bar L_0$ with the active far or near coefficient. The proof is in
Appendix~\ref{app:nonconvex}.

\begin{theorem}[Far-regime stationarity]
\label{thm:far}
Assume $f^\star>-\infty$ and that $0,\ldots,N-1$ are far, $N\ge1$. Let $\gamma_{\min}:=\min_{1\le i\le N}\gamma_i$. If $\gamma_N=0$, then $\gamma_{\min}=0$ and no ratio is needed. Otherwise,
\begin{equation}
  \label{eq:far-min-bound-main}
  \gamma_{\min}
  \le
  \left[
  \frac{(2M_{p,1})^{1/p}(f(x_0)-f^\star)}{c_pN}
  \left(\frac{\gamma_0}{\gamma_N}\right)^{\alpha/(pN)}
  \right]^{\frac{p}{p+1-\alpha}}.
\end{equation}
Consequently, if $\gamma_i\ge\eps>0$ for $0\le i\le N$, then
\begin{equation}
  \label{eq:far-complexity-main}
  N
  \le
  \frac{(2M_{p,1})^{1/p}(f(x_0)-f^\star)}{c_p\eps^{(p+1-\alpha)/p}}
  +\frac{\alpha}{p}\log\frac{\gamma_0}{\eps}.
\end{equation}
Thus the leading far-regime complexity is
\[
  O\!\left(M_{p,1}^{1/p}(f(x_0)-f^\star)\eps^{-(p+1-\alpha)/p}\right).
\]
In the affine case $\alpha=1$, this becomes $O(\eps^{-1})$ for every tensor order $p$.
\end{theorem}

\begin{theorem}[Near-regime stationarity]
\label{thm:near}
Assume $f^\star>-\infty$ and that $k_0,\ldots,k_0+N-1$ are near, $N\ge1$. Then
\begin{equation}
  \label{eq:near-min-bound-main}
  \min_{k_0+1\le i\le k_0+N}\gamma_i
  \le
  \left[
  \frac{(2M_{p,0})^{1/p}(f(x_{k_0})-f^\star)}{c_pN}
  \right]^{p/(p+1)}.
\end{equation}
In particular, if $\gamma_i\ge\eps>0$ for $i=k_0+1,\ldots,k_0+N$, then
\begin{equation}
  \label{eq:near-complexity-main}
  N
  \le
  \frac{(2M_{p,0})^{1/p}(f(x_{k_0})-f^\star)}{c_p\eps^{(p+1)/p}}.
\end{equation}
This is the classical regularized tensor exponent with the local coefficient $M_{p,0}$.
\end{theorem}

The next section controls transitions between these regimes.

\section{Finite switching and global structure}
\label{sec:switching}

At each near-to-far exit the step consumes at least the amount in \eqref{eq:exit-cost} from the finite budget \eqref{eq:step-budget}.

\begin{theorem}[Finite near-to-far switching]
\label{thm:switching}
Assume $f^\star>-\infty$, $M_{p,1}>0$, and $\alpha>0$. Then $S_{\rm out}$ is finite and
\begin{equation}
  \label{eq:switching-bound-main}
  |S_{\rm out}|
  \le
  \frac{f(x_0)-f^\star}{a_pM_{p,0}}
  \left(\frac{2b_pM_{p,0}}{\tau_p}\right)^{(p+1)/p}.
\end{equation}
In the affine case $\alpha=1$, where $\tau_p=M_{p,0}/M_{p,1}$,
\begin{equation}
  \label{eq:switching-bound-affine-main}
  |S_{\rm out}|
  \le
  \frac{f(x_0)-f^\star}{a_pM_{p,0}}
  (2b_pM_{p,1})^{(p+1)/p}.
\end{equation}
\end{theorem}

\paragraph{Interpretation of the switching scale.}
If one evaluates the far-regime theorem at the threshold $\eps=\tau_p$, the leading scale is
\begin{equation}
  \label{eq:far-at-threshold}
  \frac{M_{p,1}^{1/p}(f(x_0)-f^\star)}{\tau_p^{(p+1-\alpha)/p}}.
\end{equation}
For $\alpha=1$, this is of order
\begin{equation}
  \label{eq:threshold-scale-affine}
  (f(x_0)-f^\star)\frac{M_{p,1}^{(p+1)/p}}{M_{p,0}}.
\end{equation}
The exit bound \eqref{eq:switching-bound-affine-main} has the same parameter scaling. This comparison controls the number of exits. Appendix~\ref{app:detailed-far-proof} gives a separate bound on the number of iterates above any positive gradient tolerance across all regimes.

\begin{theorem}[Global structural theorem]
\label{thm:global-structure}
Assume $f^\star>-\infty$, $M_{p,1}>0$, and $\alpha>0$. Then the following statements hold.
\begin{enumerate}[label=(\roman*)]
  \item Every uninterrupted far block is finite. More precisely, if $k,k+1,\ldots,k+N-1$ are far and $\gamma_i\ge\eps>0$ for all $i=k,\ldots,k+N$, then
  \begin{equation}
    \label{eq:far-block-start-k}
    N
    \le
    \frac{(2M_{p,1})^{1/p}(f(x_k)-f^\star)}{c_p\eps^{(p+1-\alpha)/p}}
    +\frac{\alpha}{p}\log\frac{\gamma_k}{\eps}.
  \end{equation}
  \item The number of near-to-far exits is finite and satisfies \eqref{eq:switching-bound-main}.
  \item Consequently, the number of far blocks is finite. Hence there exists an index $K_{\rm near}$ such that every iteration $k\ge K_{\rm near}$ is near.
  \item For every $N\ge1$,
  \begin{equation}
    \label{eq:eventual-near-rate}
    \min_{K_{\rm near}+1\le i\le K_{\rm near}+N}\gamma_i
    \le
    \left[
    \frac{(2M_{p,0})^{1/p}(f(x_{K_{\rm near}})-f^\star)}{c_pN}
    \right]^{p/(p+1)}.
  \end{equation}
\end{enumerate}
\end{theorem}

The far regime is transient. Proposition~\ref{prop:holder-phases} extends the argument to $\nu$-H\"older $p$-th derivatives. With a $(p+\nu)$-power regularizer the far and near exponents become $(p+\nu-\alpha)/(p+\nu-1)$ and $(p+\nu)/(p+\nu-1)$.

\section{Convex consequences}
\label{sec:convex}

Assume now that $f$ is convex, the minimum is attained at $x^\star$, and the initial level set
\[
  S:=\{x:f(x)\le f(x_0)\}
\]
is bounded. Since the method is monotone, all iterates remain in $S$. Define
\[
  \Delta_k:=f(x_k)-f(x^\star),
  \qquad
  D:=\sup_{x\in S}\norm{x-x^\star},
  \qquad
  G_S:=\sup_{x\in S}\norm{\nabla f(x)},
\]
\[
  \bar L_S:=M_{p,0}+M_{p,1}G_S^\alpha.
\]
Convexity gives the basic conversion
\begin{equation}
  \label{eq:convex-gap-grad-main}
  \Delta_k\le\ip{\nabla f(x_k)}{x_k-x^\star}\le D\gamma_k.
\end{equation}

\begin{theorem}[Global convex fallback]
\label{thm:convex-fallback}
For all $N\ge0$,
\begin{equation}
  \label{eq:convex-fallback-rate}
  f(x_N)-f(x^\star)
  \le
  \frac{A_S}{(N+1)^p},
\end{equation}
where one can take, with $C_p:=2(2^p-1)$,
\begin{equation}
  \label{eq:AS-main}
  A_S:=\max\left\{\Delta_0,
  \left(\frac{C_p\bar L_S^{1/p}D^{1+1/p}}{c_p}\right)^p
  \right\}.
\end{equation}
For $N\ge1$, with an implicit constant depending only on $p,a_p,b_p$,
\[
  f(x_N)-f(x^\star)
  =O\!\left(\frac{(M_{p,0}+M_{p,1}G_S^\alpha)D^{p+1}}{N^p}\right).
\]
\end{theorem}

For the regime refinements assume $M_{p,1}>0$, $\alpha>0$ and $D>0$. We consider positive gaps, since a zero gap persists by monotonicity. The blockwise refinements are summarized next and proved in Appendix~\ref{app:convex-proofs}.

\begin{corollary}[Convex block consequences]
\label{thm:convex-far}
\label{thm:convex-near}
\label{cor:post-transition}
If all indices $k,\ldots,k+N$ are far, then $\Delta_{k+N}\le q_f^N\Delta_k$ with
\[
  q_f:=\left(1+\frac{c_p\tau_p^{1/p}}{D(2M_{p,1}G_S^\alpha)^{1/p}}\right)^{-1}<1.
\]
If $k,\ldots,k+N-1$ are near and $N\ge1$, then $\Delta_{k+N}=O(M_{p,0}D^{p+1}/N^p)$, with the same dependence of the implicit constant. After the final far block, if any, this bound applies for every remaining horizon.
\end{corollary}

\begin{corollary}[Strongly convex phases and local tensor order]
\label{cor:strongly-convex-phases}
Assume additionally that $f$ is $\mu$-strongly convex and put
\[
  \beta_p:=\frac{p+1}{2p},
  \qquad
  \rho(B,\Delta):=
  \left(
    1+
    \frac{c_p(2\mu)^{\beta_p}}
    {B^{1/p}\Delta^{1-\beta_p}}
  \right)^{-1}.
\]
If $k,\ldots,k+N-1$ are near, then
\[
  \Delta_{k+N}\le \rho(2M_{p,0},\Delta_k)^N\Delta_k.
\]
If $k,\ldots,k+N$ are far, the same inequality holds with factor
$\min\{q_f,\rho(2M_{p,1}G_S^\alpha,\Delta_k)\}$.

For $p\ge2$, consider an exact tensor step and suppose locally that
$\|\Df^j f(x_k)\|\le B_j$ for $j=3,\ldots,p$. If
\[
  \sum_{j=2}^{p-1}\frac{B_{j+1}}{j!}r_k^{j-1}\le\frac{\mu}{2}
\]
(the sum is empty for $p=2$), then on the near phase
\[
  \gamma_{k+1}
  \le
  \frac{2^{p+1}b_pM_{p,0}}{\mu^p}\gamma_k^p.
\]
For exact steps the stability condition holds eventually. Hence the gradient norm converges to zero with order at least $p$.
\end{corollary}

The global $O(N^{-p})$ bound thus coexists with linear contraction on far blocks, linear contraction on near blocks under strong convexity and, for exact steps with $p\ge2$ under strong convexity, a final local phase of order at least $p$.

\section{Regime experiments}
\label{sec:experiments}

\begin{figure}[H]
  \centering
  \includegraphics[width=\linewidth]{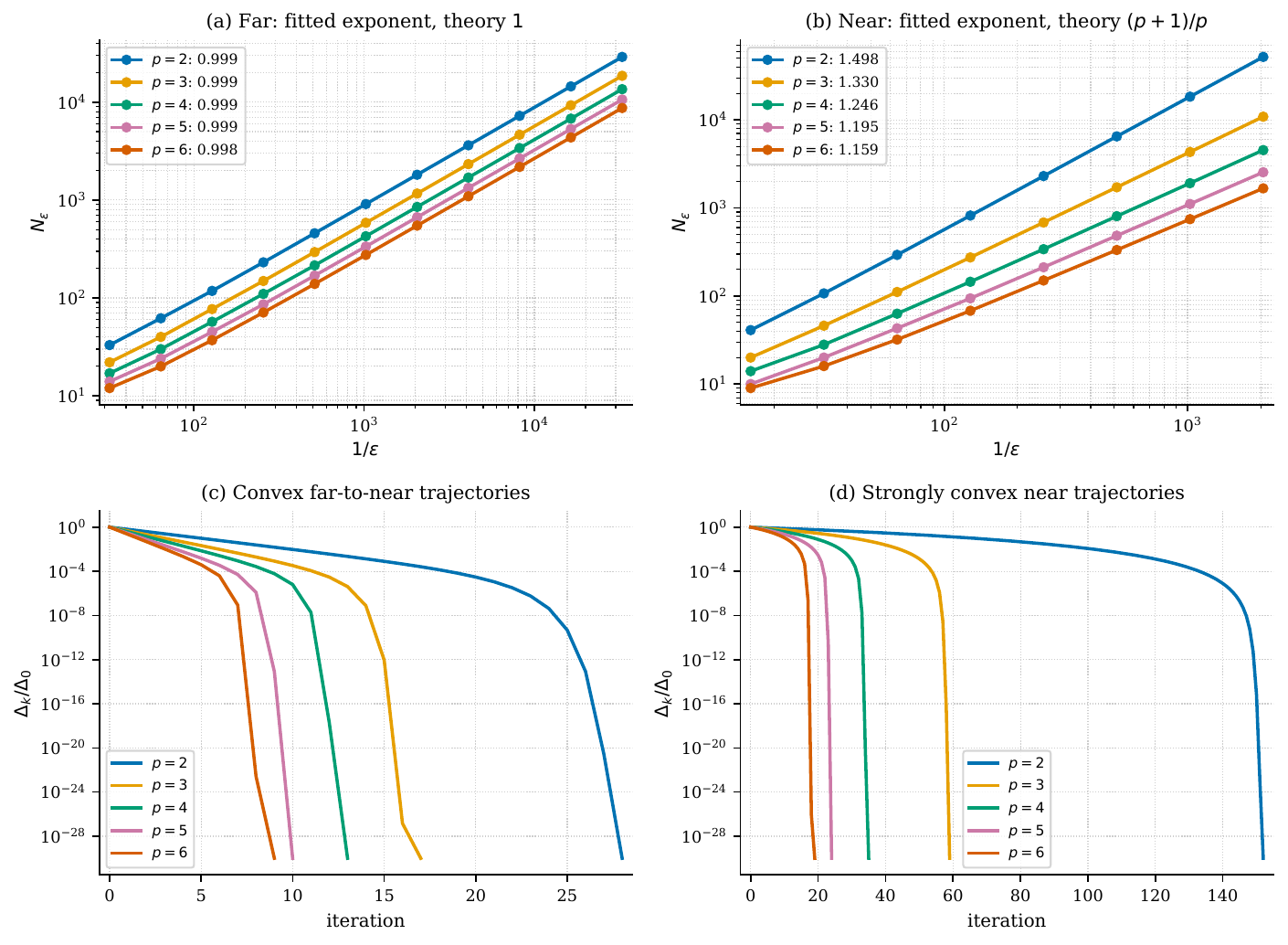}
  \caption{Regime diagnostics for $p=2,\ldots,6$. The top panels show the number of steps to reach tolerance $\varepsilon$. The bottom panels show normalized objective gaps. Tables~\ref{tab:far-scaling-fits} and~\ref{tab:near-scaling-fits} report fitted exponents.}
  \label{fig:regime-summary-main}
\end{figure}

We test the predicted exponents on smooth functions indexed by the stopping tolerance. We check the regime at each pre-stopping iterate. Figure~\ref{fig:regime-summary-main} summarizes four complementary diagnostics for
$p=2,\ldots,6$.

All $55$ far and $40$ near runs pass these checks. At the smallest tolerances, relative errors in the normalized counts are below $4\times10^{-4}$ and $1.8\times10^{-3}$, respectively (Propositions~\ref{prop:far-corridor} and~\ref{prop:near-corridor}). The convex far fits have $R^2>0.994$. On the quadratic, $\gamma_{k+1}/(K_p^{\mathrm{loc}}\gamma_k^p)$ approaches one, where $K_p^{\mathrm{loc}}=(2p+1)M_{p,0}/p!$ (Appendix~\ref{app:phase-protocol}). The additional tests and ablations are reported in Appendix~\ref{app:full-numerics}.

\section{Conclusion}
For affine gradient dependence, the far-regime exponent is one at every tensor order $p$, while the near-regime exponent $(p+1)/p$ decreases with $p$. Exact steps attain both exponents on the corridor families. Each far block is finite, and the step budget limits the number of returns, so the iterates eventually stay in the near regime. Choosing $p$ in practice also requires accounting for the cost of derivatives and subproblem solves.

\bibliographystyle{icomp2026_conference}
\begingroup
\raggedright
\bibliography{references}
\endgroup

\Needspace{20\baselineskip}
\appendix

\section*{Appendix contents}
\addcontentsline{toc}{section}{Appendix contents}
\begin{enumerate}[label=\textbf{\Alph*.},leftmargin=*]
  \item \textbf{Core proof chain.} Taylor remainders, tensor-step interface, nonconvex stationarity, convex and strongly convex phase consequences, local tensor order, endpoint consistency, and the $p=2$ specialization.
  \item \textbf{Switching logic and phase structure.} Switching diagram, block decomposition, switching budget, and phase-wise stopping interpretation.
  \item \textbf{Model classes and verification routes.} Concrete examples, localized/tube-based AHGS verification, far- and near-corridor families attaining the phase exponents, degenerate cases, and the assumption/result map.
  \item \textbf{H\"older-AHGS extension.} H\"older Taylor remainders, the $(p+\nu)$-power regularizer, phase exponents, and switching budget.
  \item \textbf{Robustness.} Approximate tensor steps and additive interface errors.
  \item \textbf{Full numerical experiments and figures.} Exact orders $p=2,\ldots,6$, far/near scaling, convex phase plots, high-dimensional tests, and stress tests.
  \item \textbf{Numerical details and reproducibility.} Objective functions, subproblem solvers, stopping criteria, and estimation of convergence rates.
\end{enumerate}

\section{Core proof chain}
\subsection{Taylor remainder bounds}
\label{app:taylor}

Let $\psi(t)=f(x+ts)$. The anchored condition gives
\[
  \norm{\Df^pf(x+ts)-\Df^pf(x)}\le tL_p(x)\norm{s}.
\]
The integral remainder formula yields
\[
  f(x+s)-T_p(x;s)
  =\frac{1}{(p-1)!}\int_0^1(1-t)^{p-1}
  \bigl(\Df^pf(x+ts)-\Df^pf(x)\bigr)[s]^p\,dt.
\]
Therefore
\[
  |f(x+s)-T_p(x;s)|
  \le \frac{L_p(x)\norm{s}^{p+1}}{(p-1)!}
  \int_0^1 t(1-t)^{p-1}\,dt
  =\frac{L_p(x)}{(p+1)!}\norm{s}^{p+1}.
\]
For the gradient remainder, apply the same integral formula to the vector-valued map $\nabla f(x+ts)$ expanded to order $p-1$. This gives
\[
  \nabla f(x+s)-\nabla_sT_p(x;s)
  =\frac{1}{(p-2)!}\int_0^1(1-t)^{p-2}
  \bigl(\Df^pf(x+ts)-\Df^pf(x)\bigr)[s]^{p-1}\,dt
\]
for $p\ge2$. Hence
\[
  \norm{\nabla f(x+s)-\nabla_sT_p(x;s)}
  \le
  \frac{L_p(x)\norm{s}^{p}}{(p-2)!}\int_0^1 t(1-t)^{p-2}\,dt
  =\frac{L_p(x)}{p!}\norm{s}^{p}.
\]
For $p=1$, the gradient bound is exactly \eqref{eq:ahgs} with $\tau=1$.

\subsection{Tensor steps and the one-step mechanism}
\label{app:interface}

\paragraph{Proof of Proposition~\ref{prop:exact-tensor}.}
The model $\Omega_k$ is continuous and coercive because the positive regularizer of degree $p+1$ dominates the Taylor polynomial at infinity. A global minimizer therefore exists. Since $h_k$ globally minimizes $\Omega_k$, $\Omega_k(h_k)\le\Omega_k(0)=f(x_k)$. Thus
\[
  T_p(x_k;h_k)+\frac{\kappa L_k}{(p+1)!}r_k^{p+1}
  \le f(x_k).
\]
By the Taylor upper bound,
\[
  f(x_{k+1})\le T_p(x_k;h_k)+\frac{L_k}{(p+1)!}r_k^{p+1}.
\]
Combining the two inequalities gives
\[
  f(x_k)-f(x_{k+1})
  \ge \frac{(\kappa-1)L_k}{(p+1)!}r_k^{p+1}.
\]
The first-order optimality condition for the exact tensor subproblem is
\[
  \nabla_hT_p(x_k;h_k)+\frac{\kappa L_k}{p!}r_k^{p-1}h_k=0.
\]
Here $r_k^{p-1}h_k$ is zero when $h_k=0$. Together with the gradient Taylor remainder this gives
\[
  \gamma_{k+1}
  \le \frac{L_k}{p!}r_k^p+\frac{\kappa L_k}{p!}r_k^p
  =\frac{(\kappa+1)L_k}{p!}r_k^p.
\]
This proves \eqref{eq:apbp}.

\paragraph{Proof of Theorem~\ref{thm:one-step}.}
From $\gamma_{k+1}\le b_pL_kr_k^p$ we get
\[
  r_k\ge \left(\frac{\gamma_{k+1}}{b_pL_k}\right)^{1/p}.
\]
Substituting this lower bound into $f(x_k)-f(x_{k+1})\ge a_pL_kr_k^{p+1}$ gives
\[
  f(x_k)-f(x_{k+1})
  \ge a_pL_k\left(\frac{\gamma_{k+1}}{b_pL_k}\right)^{(p+1)/p}
  =a_pb_p^{-(p+1)/p}L_k^{-1/p}\gamma_{k+1}^{(p+1)/p}.
\]

\paragraph{Certified backtracking.}
The proof above with the accepted $\widehat L$ gives \eqref{eq:interface-main} with $\widehat L$ in place of $L_k$. Eliminating the step length first yields \eqref{eq:one-step} with $c_p$ replaced by $c_p\beta^{-1/p}$ since $\widehat L<\beta L_k$. The step budget uses $\widehat L\ge M_{p,0}$ and the exit bound uses $\widehat L<2\beta M_{p,0}$ on near steps. Thus the regime exponents persist, with $b_p$ replaced by $\beta b_p$ in the exit estimate. A lower bound proportional to $L_k$ on the trial coefficient is unnecessary for these conclusions.

\subsection{Far/near stationarity theorems}
\label{app:nonconvex}

\paragraph{Proof of the global bound \eqref{eq:global-stationarity-main}.}
Monotonicity keeps every iterate in the initial level set, so $L_k\le\bar L_0$.
Set
\[
  B:=\frac{\bar L_0^{1/p}(f(x_0)-f^\star)}
           {c_p\varepsilon^{(p+1)/p}},
  \qquad
  m:=1+\lfloor B\rfloor.
\]
If $T_\varepsilon>m$, then $\gamma_{k+1}>\varepsilon$ for
$k=0,\ldots,m-1$. Theorem~\ref{thm:one-step} therefore gives
\[
  f(x_k)-f(x_{k+1})
  >
  c_p\bar L_0^{-1/p}\varepsilon^{(p+1)/p}.
\]
Summing the $m$ inequalities yields
$f(x_0)-f^\star>m c_p\bar L_0^{-1/p}\varepsilon^{(p+1)/p}$,
contradicting $m>B$. Hence $T_\varepsilon\le m$, which is
\eqref{eq:global-stationarity-main}.

\paragraph{Proof of Lemma~\ref{lem:step-budget}.}
Since $L_k\ge M_{p,0}$, Assumption~\ref{ass:interface} gives
\[
  f(x_k)-f(x_{k+1})\ge a_pM_{p,0}r_k^{p+1}.
\]
Summing from $k=0$ to $T$ and using $f(x_{T+1})\ge f^\star$ gives
\[
  a_pM_{p,0}\sum_{k=0}^Tr_k^{p+1}\le f(x_0)-f(x_{T+1})\le f(x_0)-f^\star.
\]
Letting $T\to\infty$ proves the claim.

\paragraph{Proof of Lemma~\ref{lem:exit-cost}.}
If $k\in S_{\rm out}$, then $\gamma_k\le\tau_p$, so $L_k\le2M_{p,0}$. Also $\gamma_{k+1}>\tau_p$. By the second interface inequality,
\[
  \tau_p<\gamma_{k+1}\le b_pL_kr_k^p\le2b_pM_{p,0}r_k^p.
\]
Rearranging proves \eqref{eq:exit-cost}.

\paragraph{Proof of Theorem~\ref{thm:far}.}
If $\gamma_N=0$, then $\gamma_{\min}=0$ and the statement is immediate. Hence we assume $\gamma_N>0$ throughout the displayed ratio estimate. On a far block, $L_k\le2M_{p,1}\gamma_k^\alpha$. By Theorem~\ref{thm:one-step},
\[
  f(x_k)-f(x_{k+1})
  \ge \frac{c_p}{(2M_{p,1})^{1/p}}
  \frac{\gamma_{k+1}^{(p+1)/p}}{\gamma_k^{\alpha/p}}.
\]
Rewrite
\[
  \frac{\gamma_{k+1}^{(p+1)/p}}{\gamma_k^{\alpha/p}}
  =\gamma_{k+1}^{(p+1-\alpha)/p}
  \left(\frac{\gamma_{k+1}}{\gamma_k}\right)^{\alpha/p}.
\]
Let $\gamma_{\min}:=\min_{1\le i\le N}\gamma_i$. Then
\[
  f(x_k)-f(x_{k+1})
  \ge \frac{c_p\gamma_{\min}^{(p+1-\alpha)/p}}{(2M_{p,1})^{1/p}}
  \left(\frac{\gamma_{k+1}}{\gamma_k}\right)^{\alpha/p}.
\]
Summing and applying AM--GM,
\begin{align*}
  f(x_0)-f^\star
  &\ge \frac{c_p\gamma_{\min}^{(p+1-\alpha)/p}}{(2M_{p,1})^{1/p}}
  \sum_{k=0}^{N-1}\left(\frac{\gamma_{k+1}}{\gamma_k}\right)^{\alpha/p} \\
  &\ge \frac{c_pN\gamma_{\min}^{(p+1-\alpha)/p}}{(2M_{p,1})^{1/p}}
  \left(\frac{\gamma_N}{\gamma_0}\right)^{\alpha/(pN)}.
\end{align*}
This proves \eqref{eq:far-min-bound-main}. If $\gamma_{\min}\ge\eps$, then $\gamma_N\ge\eps$, so
\[
  f(x_0)-f^\star
  \ge
  \frac{c_pN\eps^{(p+1-\alpha)/p}}{(2M_{p,1})^{1/p}}
  \exp\left(-\frac{\alpha}{pN}\log\frac{\gamma_0}{\eps}\right).
\]
Using $e^{-t}\ge1-t$ for $t\ge0$ gives \eqref{eq:far-complexity-main}.

\paragraph{Proof of Theorem~\ref{thm:near}.}
On a near block, $L_k\le2M_{p,0}$. Thus
\[
  f(x_k)-f(x_{k+1})
  \ge \frac{c_p}{(2M_{p,0})^{1/p}}\gamma_{k+1}^{(p+1)/p}.
\]
Summing over $k=k_0,\ldots,k_0+N-1$ gives
\[
  f(x_{k_0})-f^\star
  \ge \frac{c_pN}{(2M_{p,0})^{1/p}}
  \left(\min_{k_0+1\le i\le k_0+N}\gamma_i\right)^{(p+1)/p}.
\]
This is equivalent to \eqref{eq:near-min-bound-main} and \eqref{eq:near-complexity-main}.

\paragraph{Proof of Theorem~\ref{thm:switching}.}
By Lemma~\ref{lem:exit-cost} each exit consumes a fixed amount of the budget in Lemma~\ref{lem:step-budget}. Summing over exits gives
\[
  |S_{\rm out}|\left(\frac{\tau_p}{2b_pM_{p,0}}\right)^{(p+1)/p}
  \le
  \sum_{k\in S_{\rm out}}r_k^{p+1}
  \le
  \frac{f(x_0)-f^\star}{a_pM_{p,0}}.
\]
Rearranging gives \eqref{eq:switching-bound-main}. Substituting $\tau_p=M_{p,0}/M_{p,1}$ gives \eqref{eq:switching-bound-affine-main}.

\paragraph{Proof of Theorem~\ref{thm:global-structure}.}
Theorem~\ref{thm:far} applied from $k$ gives \eqref{eq:far-block-start-k}. An infinite far block would satisfy this bound with $\eps=\tau_p$ for every $N$, a contradiction. This proves item (i). Item (ii) is Theorem~\ref{thm:switching}. For item (iii), observe that every far block after the initial one starts immediately after a near-to-far exit. Since the number of exits is finite and each far block is finite by item (i), there are only finitely many far iterations. Therefore there exists $K_{\rm near}$ such that all later iterations are near. Item (iv) is Theorem~\ref{thm:near} applied from $K_{\rm near}$ onward.

\subsection{Stationarity across arbitrary regime changes}
\label{app:detailed-far-proof}

\Needspace{10\baselineskip}
\begin{corollary}[Whole-trajectory bound]
Suppose $f^\star>-\infty$ and $\gamma_i\ge\eps>0$ for $0\le i\le N$. Write $\ell(t)=M_{p,0}+M_{p,1}t^\alpha$. Then
\[
 N\le\frac{(f(x_0)-f^\star)\ell(\eps)^{1/p}}{c_p\eps^{(p+1)/p}}
       +\frac1p\log\frac{L_0}{\ell(\eps)}.
\]
\end{corollary}
\begin{proof}
The function $t^{p+1}/\ell(t)$ increases on $(0,\infty)$ because
$t\ell'(t)\le\alpha\ell(t)$ and $\alpha<p+1$.
In \eqref{eq:one-step} multiply and divide by $L_{k+1}^{1/p}$. Thus
\[
 f(x_k)-f(x_{k+1})\ge
 c_p\left(\frac{\eps^{p+1}}{\ell(\eps)}\right)^{1/p}
 \left(\frac{L_{k+1}}{L_k}\right)^{1/p}.
\]
Using $u^{1/p}\ge1+p^{-1}\log u$ for $u>0$ and summing, the sum of the last factors is at least
$N+p^{-1}\log(L_N/L_0)$. Since $L_N\ge\ell(\eps)$, rearrangement proves the bound.
\end{proof}
If $\gamma_0>\eps$, the right-hand side $B_\eps$ above is finite. Thus $T_\eps$ is finite, and taking $N=T_\eps-1$ gives $T_\eps\le1+\lfloor B_\eps\rfloor$. When the threshold exists, $\ell(\eps)\le2M_{p,1}\eps^\alpha$ for $\eps>\tau_p$ and $\ell(\eps)\le2M_{p,0}$ otherwise.

\paragraph{Counting all exceedances.}
For any $\eps>0$ define $\Psi_k=\max\{0,\log(L_k/\ell(\eps))\}$ and $A_\eps=c_p(\eps^{p+1}/\ell(\eps))^{1/p}$. Then
\[
  \frac{f(x_k)-f(x_{k+1})}{A_\eps}
  \ge \mathbf{1}_{\{\gamma_{k+1}>\eps\}}+\frac{\Psi_{k+1}-\Psi_k}{p}.
\]
Indeed, if $\gamma_{k+1}>\eps$, the preceding proof applies to this step and $\log(L_{k+1}/L_k)\ge\Psi_{k+1}-\Psi_k$. Otherwise $\Psi_{k+1}=0$ and monotonicity suffices. Summing over finite prefixes and passing to the limit gives
\[
  \#\{i\ge1:\gamma_i>\eps\}\le\frac{f(x_0)-f^\star}{A_\eps}+\frac{\Psi_0}{p}.
\]
Hence $\gamma_k\to0$. Taking $\eps=\tau_p$ when the threshold exists also bounds the total number of far indices after $0$.

\subsection{Convex consequences}\label{app:convex-proofs}
\label{app:convex}

We first state the recurrence lemma used for the convex rates.

\begin{lemma}[Discrete tensor recurrence]
\label{lem:recurrence}
Let $(d_k)_{k\ge0}$ be nonnegative and satisfy
\[
  d_k-d_{k+1}\ge \eta d_{k+1}^{1+1/p}
\]
for some $\eta>0$. Set $C_p:=2(2^p-1)$ and define
\[
  A:=\max\left\{d_0,\left(\frac{C_p}{\eta}\right)^p\right\}.
\]
Then $d_N\le A/(N+1)^p$ for every $N\ge0$.
\end{lemma}

\begin{proof}
Let $\psi(t)=t+\eta t^{1+1/p}$, which is increasing on $[0,\infty)$. We prove by induction that $d_k\le A/(k+1)^p$. The case $k=0$ is true by definition of $A$. Suppose $d_k\le A/m^p$ with $m=k+1$. Set $t=A/(m+1)^p$. Since $A^{1/p}\eta\ge C_p$,
\[
  \psi(t)=\frac{A}{(m+1)^p}\left(1+\frac{\eta A^{1/p}}{m+1}\right)
  \ge \frac{A}{(m+1)^p}\left(1+\frac{C_p}{m+1}\right).
\]
For every $m\ge1$, the choice $C_p=2(2^p-1)$ gives
\[
  \left(1+\frac1m\right)^p-1
  =\sum_{j=1}^p \binom{p}{j}m^{-j}
  \le \frac{2^p-1}{m}
  \le \frac{2(2^p-1)}{m+1}
  =\frac{C_p}{m+1}.
\]
Thus $1+C_p/(m+1)\ge (1+1/m)^p$, and so $\psi(t)\ge A/m^p\ge d_k$. Since the recurrence gives $\psi(d_{k+1})\le d_k$ and $\psi$ is increasing, $d_{k+1}\le t=A/(m+1)^p$.
\end{proof}

\paragraph{Proof of Theorem~\ref{thm:convex-fallback}.}
If $D=0$, all iterates equal $x^\star$. Otherwise $D>0$ and $x_k\in S$ gives $L_k\le\bar L_S$. By Theorem~\ref{thm:one-step} and \eqref{eq:convex-gap-grad-main},
\[
  \Delta_k-\Delta_{k+1}
  \ge c_p\bar L_S^{-1/p}\gamma_{k+1}^{1+1/p}
  \ge \frac{c_p}{\bar L_S^{1/p}D^{1+1/p}}\Delta_{k+1}^{1+1/p}.
\]
Apply Lemma~\ref{lem:recurrence} with
\[
  \eta=\frac{c_p}{\bar L_S^{1/p}D^{1+1/p}}.
\]
This gives \eqref{eq:convex-fallback-rate} and \eqref{eq:AS-main}.

To remove the initial gap for $N\ge1$, suppose more generally that $L_j\le B$ for $j=k,\ldots,k+N-1$. Both endpoints of the first step belong to $S$, so $r_k\le2D$ and
\[
  \Delta_{k+1}\le D\gamma_{k+1}\le Db_p B r_k^p\le 2^p b_p B D^{p+1}.
\]
Apply Lemma~\ref{lem:recurrence} from $k+1$ for the remaining $N-1$ steps with $B$ in place of $\bar L_S$. Its induction uses only these steps. We obtain
\[
  \Delta_{k+N}\le
  \max\{2^p b_p,(C_p/c_p)^p\}\frac{B D^{p+1}}{N^p}.
\]
Taking $k=0$ and $B=\bar L_S$ proves the uniform rate.

\paragraph{Proof of Corollary~\ref{cor:post-transition}, far-block part.}
On the far block, $L_j\le2M_{p,1}G_S^\alpha$ and $\gamma_{j+1}\ge\tau_p$. By Theorem~\ref{thm:one-step},
\[
  \Delta_j-\Delta_{j+1}
  \ge \frac{c_p}{(2M_{p,1}G_S^\alpha)^{1/p}}\gamma_{j+1}^{1+1/p}.
\]
Since $\gamma_{j+1}\ge\tau_p$,
\[
  \gamma_{j+1}^{1+1/p}\ge \tau_p^{1/p}\gamma_{j+1}.
\]
By convexity, $\Delta_{j+1}\le D\gamma_{j+1}$, hence
\[
  \Delta_j-\Delta_{j+1}
  \ge
  \frac{c_p\tau_p^{1/p}}{D(2M_{p,1}G_S^\alpha)^{1/p}}\Delta_{j+1}.
\]
Rearranging gives the claimed far-block contraction.

\paragraph{Proof of Corollary~\ref{cor:post-transition}, near-block part.}
Apply the preceding uniform estimate with $B=2M_{p,0}$ on the near block. Theorem~\ref{thm:global-structure} gives the final near phase.

\paragraph{Proof of Corollary~\ref{cor:strongly-convex-phases}, linear parts.}
Minimizing the quadratic lower bound from strong convexity at $x_{j+1}$ gives
\[
  \gamma_{j+1}^2\ge2\mu\Delta_{j+1}.
\]
If $L_j\le B$ on a block, Theorem~\ref{thm:one-step} therefore gives, with
$\beta_p=(p+1)/(2p)$,
\[
  \Delta_j-\Delta_{j+1}
  \ge
  \frac{c_p(2\mu)^{\beta_p}}{B^{1/p}}
  \Delta_{j+1}^{\beta_p}.
\]
Throughout a block starting at $k$, $\Delta_{j+1}\le\Delta_k$. Since
$\beta_p\le1$,
\[
  \Delta_{j+1}^{\beta_p}
  \ge
  \Delta_k^{\beta_p-1}\Delta_{j+1}.
\]
Rearranging yields the factor $\rho(B,\Delta_k)$. Take $B=2M_{p,0}$ on a near
block and $B=2M_{p,1}G_S^\alpha$ on a far block. The far block also satisfies
the convex contraction proved above, so the smaller of the two factors is
valid.

\paragraph{Proof of Corollary~\ref{cor:strongly-convex-phases}, local part.}
The first-order condition for the exact
regularized tensor model, paired with $h_k$, is
\[
  0=
  \ip{\nabla f(x_k)}{h_k}
  +\ip{\nabla^2f(x_k)h_k}{h_k}
  +
  \sum_{j=2}^{p-1}
    \frac{\Df^{j+1}f(x_k)[h_k]^{j+1}}{j!}
  +\frac{\kappa L_k}{p!}r_k^{p+1}.
\]
Strong convexity gives $\nabla^2f(x_k)\succeq\mu I$. Dropping the nonnegative
regularizer and using the assumed derivative bounds gives
\[
  \mu r_k^2
  \le
  \gamma_kr_k+
  r_k^2\sum_{j=2}^{p-1}\frac{B_{j+1}}{j!}r_k^{j-1}
  \le
  \gamma_kr_k+\frac{\mu}{2}r_k^2.
\]
Hence $r_k\le2\gamma_k/\mu$. On the near phase $L_k\le2M_{p,0}$, and the
gradient part of Assumption~\ref{ass:interface} yields
\[
  \gamma_{k+1}
  \le b_pL_kr_k^p
  \le
  \frac{2^{p+1}b_pM_{p,0}}{\mu^p}\gamma_k^p.
\]

Since $S$ is compact and $f\in C^p$, we may take $B_j=\max_{x\in S}\|\Df^j f(x)\|$. Lemma~\ref{lem:step-budget} gives $r_k\to0$, so the stability condition holds eventually. Theorem~\ref{thm:global-structure} gives eventual near residence, and $\gamma_{k+1}\le b_p\bar L_S r_k^p\to0$ completes the proof.

\paragraph{Continuous analogue.}
\label{app:detailed-convex-recurrence}
The equality case of the recurrence in Lemma~\ref{lem:recurrence} is the implicit Euler scheme with unit step for $\dot d=-\eta d^{1+1/p}$. For $d(0)>0$, separation of variables gives $d(t)^{-1/p}=d(0)^{-1/p}+\eta t/p$, consistent with the discrete exponent $p$.

\subsection{Specialization to \texorpdfstring{$p=2$}{p=2} and sanity checks}
\label{app:p2-specialization}

For $p=2$, $\alpha=1$ and $M_{2,1}>0$, AHGS becomes
\[
  \norm{\nabla^2 f(x+\tau s)-\nabla^2f(x)}
  \le
  \tau(M_{2,0}+M_{2,1}\norm{\nabla f(x)})\norm{s}.
\]
Hence the affine far and near stationarity exponents are $1$ and $3/2$, respectively. The exit bound has the same parameter dependence as the leading far term at $\eps=M_{2,0}/M_{2,1}$,
\[
  |S_{\rm out}|=O\left((f(x_0)-f^\star)\frac{M_{2,1}^{3/2}}{M_{2,0}}\right).
\]

\paragraph{Dependence on the order.}
\label{app:sanity}
For general $\alpha>0$, the far exponent $(p+1-\alpha)/p$ gives $2-\alpha$ at $p=1$ and $(3-\alpha)/2$ at $p=2$. The corresponding near exponents are $2$ and $3/2$. As $p$ grows, the near exponent approaches $1$ and the convex rate improves to $O(N^{-p})$. The affine far exponent equals $1$ for every $p$.

\subsection{Endpoint consistency and degenerate cases}
\label{app:endpoints}
Table~\ref{tab:endpoint-consistency} uses the exact model with $\kappa>1$. Far and near rates apply when $M_{p,1}>0$ and $\alpha>0$.

\begin{table}[H]
\centering
\small
\begin{tabular}{@{}P{0.14\linewidth}P{0.24\linewidth}P{0.22\linewidth}P{0.30\linewidth}@{}}
\toprule
Case & Exact step or coefficient & Stationarity rate & Interpretation \\
\midrule
$p=1$, $\alpha=1$ & $h_k=-g_k/(\kappa L_k)$ & Far $O(\varepsilon^{-1})$, near $O(\varepsilon^{-2})$ & Specialized first-order analyses may give sharper convex bounds. \\
$p=2$, $\alpha=1$ & Cubic Newton with $\sigma_k=\kappa L_k$ & Far $O(\varepsilon^{-1})$, near $O(\varepsilon^{-3/2})$ & Recovers the cubic exponents and the exit scale. \\
$M_{p,1}=0$ & $\sigma_k=\kappa M_{p,0}$ & $O(\varepsilon^{-(p+1)/p})$ & Constant smoothness gives $O(N^{-p})$ under the convex assumptions. \\
$\alpha=0$ & $\sigma_k=\kappa(M_{p,0}+M_{p,1})$ & $O(\varepsilon^{-(p+1)/p})$ & No threshold is needed. \\
$\alpha=1$ & $\sigma_k=\kappa L_k$ with $L_k=M_{p,0}+M_{p,1}\gamma_k$ & Far $O(\varepsilon^{-1})$, near $O(\varepsilon^{-(p+1)/p})$ & The affine far exponent is independent of $p$. \\
\bottomrule
\end{tabular}
\caption{Exact tensor steps and stationarity rates in the endpoint and constant-smoothness cases.}
\label{tab:endpoint-consistency}
\end{table}

\paragraph{The boundary value $\kappa=1$ for $p=1,2$.}
For an exact step under \eqref{eq:ahgs}, $f(x_k+h_k)\le\Omega_k(h_k)$ and the gradient estimate in Appendix~\ref{app:interface} gives $b_p=2/p!$. For $p=1$, $h_k=-g_k/L_k$ and $\Omega_k(0)-\Omega_k(h_k)=L_k r_k^2/2$. For $p=2$, write $H_k=\nabla^2 f(x_k)$. Comparing $\Omega_k(h_k)$ with $\Omega_k(-h_k)$ gives $\langle g_k,h_k\rangle\le0$. By model stationarity,
\[
 h_k^\top H_k h_k=-\langle g_k,h_k\rangle-L_k r_k^3/2\ge-L_k r_k^3/2.
\]
Substitution yields
\[
 \Omega_k(0)-\Omega_k(h_k)=\tfrac12 h_k^\top H_k h_k+\tfrac13 L_k r_k^3
 \ge L_k r_k^3/12.
\]
Thus \eqref{eq:interface-main} holds with $a_1=1/2$ and $a_2=1/12$, respectively, so the exponents in Table~\ref{tab:endpoint-consistency} remain valid at these two endpoints.

\section{Switching logic and phase structure}
Assume $M_{p,1}>0$, $\alpha>0$ and $f^\star>-\infty$ throughout this appendix.

\subsection{Switching diagram}
\label{app:expanded-switching}
The two coefficient bounds determine the block exponents, while the cost of an exit controls the number of blocks.
\[
\begin{array}{ccl}
\gamma_k>\tau_p &\Longrightarrow& L_k\le2M_{p,1}\gamma_k^\alpha
\quad\Longrightarrow\quad \text{far exponent }(p+1-\alpha)/p,\\[3pt]
\gamma_k\le\tau_p &\Longrightarrow& L_k\le2M_{p,0}
\quad\Longrightarrow\quad \text{near exponent }(p+1)/p,\\[3pt]
\gamma_k\le\tau_p<\gamma_{k+1}
&\Longrightarrow& r_k^{p+1}>\left(\tau_p/(2b_pM_{p,0})\right)^{(p+1)/p},\\[3pt]
|S_{\rm out}|<\infty
&\Longrightarrow& \text{finitely many far blocks.}
\end{array}
\]

\subsection{Block decomposition}
\label{app:detailed-blocks}
Write $\mathcal F=\{k\ge0:\gamma_k>\tau_p\}$ and $\mathcal N=\{k\ge0:\gamma_k\le\tau_p\}$. A far block is a maximal interval of consecutive indices in $\mathcal F$. It may a priori be infinite. The near blocks are defined using $\mathcal N$.

\begin{lemma}[Starts of noninitial far blocks]
\label{lem:block-starts-after-exit}
If a far block starts at $u>0$, then $u-1\in S_{\rm out}$.
\end{lemma}
\begin{proof}
Maximality gives $\gamma_{u-1}\le\tau_p<\gamma_u$, as required.
\end{proof}

\begin{lemma}[Far blocks are controlled by exits]
\label{lem:far-block-count}
The collection $\mathcal B_F$ of far blocks satisfies $|\mathcal B_F|\le |S_{\rm out}|+1$.
\end{lemma}
\begin{proof}
Lemma~\ref{lem:block-starts-after-exit} maps distinct noninitial blocks to distinct exits. At most one block can start at $0$.
\end{proof}

\subsection{Length of a far block at the threshold}
\begin{lemma}[Far block length at the threshold]
\label{lem:far-threshold-length}
If $k,k+1,\ldots,k+N-1$ are far and $N\ge1$, then
\[
  N\le 1+
  \frac{(2M_{p,1})^{1/p}(f(x_k)-f^\star)}{c_p\tau_p^{(p+1-\alpha)/p}}
  +\frac{\alpha}{p}\log\frac{\gamma_k}{\tau_p}.
\]
\end{lemma}
\begin{proof}
For $N=1$ the claim is immediate. Otherwise apply Theorem~\ref{thm:far} with $\eps=\tau_p$ to the first $N-1$ steps. Their endpoint $x_{k+N-1}$ is still far, whereas $x_{k+N}$ may already be near. Adding the last step proves the claim.
\end{proof}

\begin{lemma}[No infinite far block]
\label{lem:no-infinite-far-block}
Every far block is finite.
\end{lemma}
\begin{proof}
For an infinite block starting at $k$, Lemma~\ref{lem:far-threshold-length} would bound the length of every finite prefix by a constant independent of $N$.
\end{proof}

\begin{lemma}[Finitely many far blocks]
\label{lem:finitely-many-far-blocks}
In fact, $|\mathcal B_F|=|S_{\rm out}|+\mathbf{1}_{\{\gamma_0>\tau_p\}}<\infty$.
\end{lemma}
\begin{proof}
Every exit at $k$ starts a far block at $k+1$. This inverts the map in Lemma~\ref{lem:far-block-count} on noninitial blocks. The remaining block exists precisely when $\gamma_0>\tau_p$. Finiteness follows from Theorem~\ref{thm:switching}.
\end{proof}

\subsection{Switching budget}
\label{app:detailed-switching-budget}
Only the final step of a near block can be an exit. The length of that block does not enter the exit count. Indeed, for $E_m=S_{\rm out}\cap\{0,\ldots,m-1\}$, Lemmas~\ref{lem:exit-cost} and~\ref{lem:step-budget} imply
\[
  |E_m|
  \left(\frac{\tau_p}{2b_pM_{p,0}}\right)^{(p+1)/p}
  \le \sum_{k\in E_m}r_k^{p+1}
  \le \sum_{k=0}^{m-1}r_k^{p+1}
  \le \frac{f(x_0)-f^\star}{a_pM_{p,0}}.
\]
The non-strict inequality covers $E_m=\varnothing$. Letting $m\to\infty$ proves \eqref{eq:switching-bound-main}. By Lemmas~\ref{lem:far-block-count} and~\ref{lem:no-infinite-far-block}, there are finitely many far indices. Hence there exists $K_{\rm near}$ with $\gamma_k\le\tau_p$ for all $k\ge K_{\rm near}$, and Theorem~\ref{thm:near} applies from that point onward.

\subsection{General-\texorpdfstring{$\alpha$}{alpha} scale of the switching bound}

The switching bound can be written in terms of $(M_{p,0},M_{p,1},\alpha)$ by substituting
\[
  \tau_p=\left(\frac{M_{p,0}}{M_{p,1}}\right)^{1/\alpha}.
\]
This gives
\[
  |S_{\rm out}|
  \le
  \frac{f(x_0)-f^\star}{a_pM_{p,0}}
  (2b_pM_{p,0})^{(p+1)/p}
  \left(\frac{M_{p,1}}{M_{p,0}}\right)^{(p+1)/(\alpha p)}.
\]
Equivalently,
\[
  |S_{\rm out}|
  \le
  \frac{(2b_p)^{(p+1)/p}}{a_p}
  (f(x_0)-f^\star)
  M_{p,0}^{\frac{p+1}{p}-1-\frac{p+1}{\alpha p}}
  M_{p,1}^{\frac{p+1}{\alpha p}}.
\]
For $\alpha=1$, this reduces to
\[
  |S_{\rm out}|=O\!\left((f(x_0)-f^\star)\frac{M_{p,1}^{(p+1)/p}}{M_{p,0}}\right),
\]
which matches the far-at-threshold scale in \eqref{eq:threshold-scale-affine}.

\subsection{Phase-wise stopping interpretation}
\label{app:phase-stopping}
Fix $\eps>0$ and $N\ge1$. On $N$ consecutive far steps starting at $k$, either $\min_{k\le i\le k+N}\gamma_i\le\eps$ or \eqref{eq:far-block-start-k} bounds $N$. On $N$ consecutive near steps starting at $k$, either $\min_{k+1\le i\le k+N}\gamma_i\le\eps$ or \eqref{eq:near-complexity-main} bounds $N$. Both tests include the endpoint $x_{k+N}$. Appendix~\ref{app:detailed-far-proof} also covers sequences that cross the threshold repeatedly.

For $\alpha=1$ the leading terms scale as follows, with the logarithmic correction in \eqref{eq:far-block-start-k} omitted.
\[
\begin{array}{ccl}
\text{far stationarity} &:& O\!\left(M_{p,1}^{1/p}(f(x_0)-f^\star)\eps^{-1}\right),\\[2mm]
\text{near stationarity} &:& O\!\left(M_{p,0}^{1/p}(f(x_0)-f^\star)\eps^{-(p+1)/p}\right),\\[2mm]
\text{near-to-far exits} &:& O\!\left((f(x_0)-f^\star)M_{p,1}^{(p+1)/p}/M_{p,0}\right).
\end{array}
\]
For $p=2$, the switching scale becomes $O((f(x_0)-f^\star)M_{2,1}^{3/2}/M_{2,0})$, recovering the same type of scaling as the cubic-regime picture.

\section{Model classes, examples, and verification routes}

\subsection{Global and local assumptions}
\label{app:examples}

Definition~\ref{def:ahgs} applies to all segments. For a given sequence of accepted steps, the two Taylor remainders only require the bound along those steps. To justify termination of a geometric search one must also control the relevant trial segments.

For $f(t)=e^t-t-1$, the pointwise bound $f^{(p+1)}(t)=e^t\le1+|f'(t)|$ gives the anchored estimate on segments with $0\le x+\tau s\le x$, since $e^{x+\tau s}\le e^x$. It fails on the entire nonnegative ray. At $x=0$, the ratio $(e^s-1)/s$ is unbounded as $s\to\infty$.

\subsection{Proof of the main high-dimensional example}
\label{app:main-example-proof}
We prove Proposition~\ref{prop:main-example}. For the separable exponential objective
\[
  f_d(x)=\sum_{i=1}^d(e^{x_i}-x_i-1),
\]
we treat $p=1$ and $p\ge2$ separately. For $p\ge2$ and unit directions $u_1,\ldots,u_p$,
\[
  \Df^p f_d(x)[u_1,\ldots,u_p]
  =\sum_{i=1}^d e^{x_i}(u_1)_i\cdots (u_p)_i.
\]
Thus, by generalized H\"older and $\|u_j\|_p\le\|u_j\|_2$ for $p\ge2$,
\[
  \norm{\Df^p f_d(x+\tau s)-\Df^p f_d(x)}
  \le \max_i |e^{x_i+\tau s_i}-e^{x_i}|.
\]
If $x+\theta s$ stays between $0$ and $x$ coordinatewise for $0\le\theta\le\tau$, the mean-value theorem gives
\[
  |e^{x_i+\tau s_i}-e^{x_i}|
  \le \tau e^{x_i}|s_i|
  \le \tau \max_j e^{x_j}\norm{s}.
\]
For $p=1$, the Euclidean norm of the gradient difference satisfies
\[
  \norm{\nabla f_d(x+\tau s)-\nabla f_d(x)}
  =\left\|\int_0^\tau \operatorname{Diag}(e^{x+\theta s})s\,d\theta\right\|
  \le \tau \max_j e^{x_j}\norm{s},
\]
again using the coordinatewise monotonicity of the segment. Since $x\in\R_+^d$, we have
\[
  \max_j e^{x_j}=1+\max_j(e^{x_j}-1)
  \le 1+\norm{\nabla f_d(x)}.
\]
Combining the last displays proves the claimed anchored affine bound for every $p\ge1$.

\subsection{Additional examples and verification routes}
\label{app:more-examples}

We give sufficient conditions for the two forms of AHGS and identify the dependence of the constants on the region and the model.

\subsection{Classical Lipschitz-\texorpdfstring{$p$-th}{p-th} derivative as a degenerate case}

Assume that $f\in C^{p+1}$ and that a constant $L>0$ satisfies
\[
  \norm{\Df^{p+1}f(z)}\le L
  \qquad \text{for all } z\text{ in the region of interest}.
\]
Then for every $x,s$ and $\tau\in[0,1]$ such that the segment is contained in that region,
\[
  \Df^pf(x+\tau s)-\Df^pf(x)
  =\int_0^\tau \Df^{p+1}f(x+\theta s)[s] \,d\theta.
\]
Therefore
\[
  \norm{\Df^pf(x+\tau s)-\Df^pf(x)}
  \le \int_0^\tau L\norm{s}\,d\theta
  =\tau L\norm{s}.
\]
This proves AHGS on these segments with $M_{p,0}=L$ and $M_{p,1}=0$, giving the classical regularized tensor estimates.

\subsection{Localized AHGS on a bounded tube}

Let $f\in C^{p+1}$ and let $\mathcal T$ be a closed tube containing all model segments $x_k+\tau h_k$, $\tau\in[0,1]$. If
\[
  L_{\mathcal T}:=\sup_{z\in\mathcal T}\norm{\Df^{p+1}f(z)}<\infty,
\]
then AHGS holds along the trajectory with $M_{p,1}=0$ and any positive $M_{p,0}\ge L_{\mathcal T}$. More generally, if there are constants $A_0>0$ and $A_1\ge0$ such that for every base point $x$ on the trajectory and every $z$ on a model segment starting from $x$,
\[
  \norm{\Df^{p+1}f(z)}\le A_0+A_1\norm{\nabla f(x)}^\alpha,
\]
then AHGS holds on the trajectory with $M_{p,0}=A_0$ and $M_{p,1}=A_1$.

Integrating along the segment yields
\[
  \norm{\Df^pf(x+\tau s)-\Df^pf(x)}
  \le \int_0^\tau \norm{\Df^{p+1}f(x+\theta s)}\norm{s}\,d\theta
  \le \tau(A_0+A_1\norm{\nabla f(x)}^\alpha)\norm{s}.
\]

\subsection{Finite-dimensional inverse inequalities}

Fix $\rho>0$ and $f\in C^{p+1}$. For every segment anchored at $x$ under consideration, every point $z$ on it and every unit vector $u$, suppose that
$\phi_{z,u}(t)=f(z+\rho tu)$ belongs on $[0,1]$ to a common finite-dimensional space $V\subset C^{p+1}[0,1]$. Assume throughout these enlarged neighborhoods that
\[
  \norm{\nabla^2 f(z+\rho tu)}\le H(x):=H_0+H_1\norm{\nabla f(x)}^\alpha,
  \qquad H_0>0,\quad H_1\ge0.
\]
On the finite-dimensional image $\{\phi'':\phi\in V\}$, differentiation of order $p-1$ is bounded in the uniform norm. Hence for some $K_p>0$ depending on $V$ and $p$,
\[
  \norm{\phi^{(p+1)}}_\infty\le K_p\norm{\phi''}_\infty
  \quad(\phi\in V).
\]
Writing $m=p+1$ and $A=\Df^m f(z)$ gives
\[
  |A[u]^m|=\rho^{-m}|\phi_{z,u}^{(m)}(0)|
  \le K_p\rho^{1-p} H(x).
\]
This bound holds in every direction at the same $z$. For unit $u_1,\ldots,u_m$, the real polarization identity gives
\[
  A[u_1,\ldots,u_m]=
  \frac{1}{2^m m!}\sum_{\epsilon\in\{-1,1\}^m}
  \Bigl(\prod_{j=1}^m\epsilon_j\Bigr)
  A\Bigl[\sum_{j=1}^m\epsilon_j u_j\Bigr]^m.
\]
Each vector sum has norm at most $m$. Integrating the resulting operator norm bound along the original segment proves AHGS with
$M_{p,i}=(m^m/m!)K_p\rho^{1-p}H_i$ for $i=0,1$.
This argument applies, for instance, to polynomial restrictions of uniformly bounded degree. A bound in the direction of the step alone would not justify polarization.

\subsection{Separable exponential example on bounded steps}

Consider the one-dimensional function
\[
  f(t)=e^t-t-1.
\]
Then $f'(t)=e^t-1$, and $f^{(q)}(t)=e^t$ for all $q\ge2$. Fix a base point $x$ and restrict to steps with $|s|\le R$. For any $\tau\in[0,1]$, the mean-value theorem gives
\[
  |f^{(p)}(x+\tau s)-f^{(p)}(x)|
  =|e^{x+\tau s}-e^x|
  \le \tau |s| e^{x+R}.
\]
Since $e^x\le 1+|e^x-1|=1+|f'(x)|$, we obtain
\[
  |f^{(p)}(x+\tau s)-f^{(p)}(x)|
  \le \tau e^R(1+|f'(x)|)|s|.
\]
Thus on an $R$-bounded step tube the function satisfies affine AHGS with constants $M_{p,0}=e^R$ and $M_{p,1}=e^R$, for every $p\ge1$.

For the separable multidimensional model
\[
  f(x)=\sum_{i=1}^d \alpha_i\bigl(e^{\beta_i x_i}-\beta_i x_i-1\bigr),
  \qquad \alpha_i>0,
  \quad \beta_i>0,
\]
all higher derivatives are diagonal forms. If $\norm{s}\le R$, then for every unit collection of directions the $(p+1)$-st derivative along the segment is bounded by
\[
  \max_i \alpha_i\beta_i^{p+1}e^{\beta_i x_i+\beta_iR}.
\]
Using
\[
  \alpha_i\beta_i^{p+1}e^{\beta_i x_i}
  =\alpha_i\beta_i^{p+1}
   +\beta_i^p\alpha_i\beta_i(e^{\beta_i x_i}-1),
\]
and bounding each gradient component by the Euclidean norm yields local affine AHGS with
\[
 M_{p,0}=\max_i \alpha_i\beta_i^{p+1}e^{\beta_i R},
 \qquad M_{p,1}=\max_i\beta_i^p e^{\beta_iR}.
\]

\subsection{Polynomial examples on bounded level sets}

Let $f$ be a polynomial of degree $m\ge p+1$. On any bounded level set $S$ and any bounded model tube $\mathcal T$ generated from $S$, all derivatives of $f$ are bounded. Therefore
\[
  \sup_{z\in\mathcal T}\norm{\Df^{p+1}f(z)}<\infty,
\]
so AHGS holds locally with $M_{p,1}=0$. If, in addition, one can prove a sharper inequality of the form
\[
  \norm{\Df^{p+1}f(z)}\le M_{p,0}+M_{p,1}\norm{\nabla f(x)}^\alpha
\]
on anchored segments with $M_{p,1}>0$ and $\alpha>0$, then the regime bounds apply whenever the corresponding gradient ranges are visited.

\subsection{Limitations of a Hessian bound}

For $\phi_m(t)=m^{-2}\sin(mt)$, $m=1,2,\ldots$, direct differentiation gives
\[
  \norm{\phi_m'}_\infty=m^{-1},
  \qquad \norm{\phi_m''}_\infty=1,
  \qquad \norm{\phi_m^{(p+1)}}_\infty=m^{p-1}.
\]
A common AHGS bound would imply $\norm{\phi_m^{(p+1)}}_\infty\le M_{p,0}+M_{p,1}m^{-\alpha}$ by taking a difference quotient. This is impossible for $p\ge2$ as $m\to\infty$.

\subsection{High-dimensional separable exponential family}

For $p=2$, the model
\[
  f(x)=\sum_{i=1}^d\alpha_i(e^{\beta_i x_i}-\beta_i x_i-1)
\]
with $\alpha_i,\beta_i>0$ satisfies AHGS on coordinatewise nonincreasing nonnegative segments. Its gradient and Hessian are
\[
  \nabla f(x)_i=\alpha_i\beta_i(e^{\beta_i x_i}-1),
  \qquad
  \nabla^2 f(x)=\operatorname{Diag}(\alpha_i\beta_i^2e^{\beta_i x_i}).
\]
The third derivative in direction $u$ is
\[
  \Df^3f(x)[u,u,u]=\sum_i\alpha_i\beta_i^3e^{\beta_i x_i}u_i^3,
\]
and its operator norm is bounded by $\max_i\alpha_i\beta_i^3e^{\beta_i x_i}$. On the nonnegative orthant,
\[
  \alpha_i\beta_i^3e^{\beta_i x_i}
  =\alpha_i\beta_i^3+\beta_i^2\alpha_i\beta_i(e^{\beta_i x_i}-1)
  \le M_0+M_1\norm{\nabla f(x)},
\]
where
\[
  M_0:=\max_i\alpha_i\beta_i^3,
  \qquad
  M_1:=\max_i\beta_i^2.
\]
On these segments $e^{\beta_i z_i}\le e^{\beta_i x_i}$, so integration gives the anchored Hessian bound with $M_{2,0}=M_0$ and $M_{2,1}=M_1$.
In the cubic experiments the step satisfies
\[
  0\le -h_i=\frac{\nabla f(x)_i}{\nabla^2 f(x)_{ii}+\sigma\norm h/2}
  \le\frac{1-e^{-\beta_i x_i}}{\beta_i}\le x_i .
\]
Thus all cubic steps from $x\ge0$ stay within the stated region.

The same calculation extends to arbitrary $p\ge2$ with
\[
  M_{p,0}:=\max_i\alpha_i\beta_i^{p+1},
  \qquad
  M_{p,1}:=\max_i\beta_i^p,
\]
because the $(p+1)$-st derivative contains the factor $\alpha_i\beta_i^{p+1}e^{\beta_i x_i}$.

\subsection{Rank-one exponential ridge in arbitrary dimension}

Let $a\in\R^d\setminus\{0\}$ and consider
\[
  f(x)=e^{a^\top x}-a^\top x-1.
\]
Then
\[
  \nabla f(x)=(e^{a^\top x}-1)a,
  \qquad
  \Df^qf(x)=e^{a^\top x}a^{\otimes q},\quad q\ge2.
\]
On the half-space $a^\top x\ge0$,
\[
  e^{a^\top x}=1+\frac{\norm{\nabla f(x)}}{\norm a}.
\]
Thus
\[
  \norm{\Df^{p+1}f(x)}
  =e^{a^\top x}\norm a^{p+1}
  \le \norm a^{p+1}+\norm a^p\norm{\nabla f(x)}.
\]
Therefore AHGS holds on segments satisfying $0\le a^\top(x+\tau s)\le a^\top x$ with
\[
  M_{p,0}=\norm a^{p+1},
  \qquad
  M_{p,1}=\norm a^p,
  \qquad
  \alpha=1.
\]
If $a=0$, the objective is constant and any $M_{p,0}>0$ suffices.

\subsection{Compositions with linear maps}

Let
\[
  f(x)=\sum_{i=1}^m\alpha_i(e^{b_i^\top x}-b_i^\top x-1),
\]
where $\alpha_i>0$ and $b_i\in\R^d\setminus\{0\}$, omitting zero rows. Then
\[
  \Df^{p+1}f(x)=\sum_{i=1}^m\alpha_i e^{b_i^\top x} b_i^{\otimes(p+1)}.
\]
Consider $x$ in the cone $K=\{y:b_i^\top y\ge0\ \forall i\}$ and points $z$ of an anchored segment satisfying $b_i^\top z\le b_i^\top x$ for every $i$. Then
\[
  \norm{\Df^{p+1}f(z)}
  \le \sum_i\alpha_i\norm{b_i}^{p+1}
  +\left(\max_i\norm{b_i}^{p}\right)
  \sum_i\alpha_i\norm{b_i}(e^{b_i^\top x}-1).
\]
Let $J=\{i:b_i^\top y>0\ \text{for some } y\in K\}$. If $J$ is empty, the last sum vanishes. Otherwise choose a witness $y_i\in K$ for each $i\in J$ and normalize their sum to a unit vector $v$. Then $\eta:=\min_{i\in J}b_i^\top v/\norm{b_i}>0$ and
\[
 \norm{\nabla f(x)}\ge\ip{v}{\nabla f(x)}
 \ge\eta\sum_i\alpha_i\norm{b_i}(e^{b_i^\top x}-1).
\]
Integration gives affine AHGS with $M_{p,0}=\sum_i\alpha_i\norm{b_i}^{p+1}$ and $M_{p,1}=\eta^{-1}\max_i\norm{b_i}^p$ (or $0$ for empty $J$).

\subsection{A smooth far-corridor family and exponent attainability}
\label{app:far-corridor}

The following tolerance-indexed family attains the affine far exponent for exact steps of each order. The floor $M_{p,0}$ varies with the tolerance, so this is a statement about the method on this family, without a minimax claim for fixed parameters.

Let
\[
  S_p(z):=
  \frac{\int_0^z t^p(1-t)^p\,dt}
       {\int_0^1 t^p(1-t)^p\,dt},
  \qquad
  q_p(z):=1-S_p(z),
  \qquad z\in[0,1].
\]
The first $p$ derivatives of $S_p$ vanish at both endpoints. Set
\[
  \chi_p:=\max_{z\in[0,1]}|q_p^{(p)}(z)|,
  \qquad
  w_p:=(4\chi_p)^{1/p}.
\]
For a requested tolerance $\delta\in(0,1)$, let $R_\delta=(2\delta)^{-1}$ and define a one-dimensional objective by
\[
 \phi'_{\delta,p}(x)=
 \begin{cases}
   -2\delta, & x\le R_\delta,\\
   -2\delta\,q_p\!\left((x-R_\delta)/w_p\right),
      & R_\delta<x<R_\delta+w_p,\\
   0, & x\ge R_\delta+w_p.
 \end{cases}
\]
Choose the additive constant so that $\phi_{\delta,p}(x)=0$ on the final flat ray. In both constructions $N_\delta$ denotes the first index at which the gradient norm is at most $\delta$.

\Needspace{15\baselineskip}
\begin{proposition}[Far-corridor attainability]
\label{prop:far-corridor}
For every $p\ge1$, $\phi_{\delta,p}$ is $C^{p+1}$, bounded below by zero, and satisfies
\[
  \AHGS\!\left(p,\frac{\delta}{2},1,1\right).
\]
Run the exact order-$p$ method from $x_0=0$ with $\kappa=2p+1$ and stop at the first iterate with $|\phi'_{\delta,p}(x_k)|\le\delta$. Then every pre-stopping iterate is far and
\[
  N_\delta
  =
  \frac{1}{2h_p}\,\delta^{-1}+O_p(1),
  \qquad
  h_p:=
  \left(\frac{4p!}{5(2p+1)}\right)^{1/p}.
\]
Consequently, the affine far exponent $O(\delta^{-1})$ is asymptotically attained by exact regularized tensor steps for every order $p$.
\end{proposition}

\begin{proof}
Endpoint flatness of $S_p$ gives $\phi_{\delta,p}\in C^{p+1}(\R)$. On the transition interval,
\[
  |\phi_{\delta,p}^{(p+1)}(x)|
  \le
  \frac{2\delta\chi_p}{w_p^p}
  =\frac{\delta}{2},
\]
and the derivative vanishes outside that interval. Hence $\phi_{\delta,p}^{(p)}$ is globally Lipschitz with constant $\delta/2$, which implies the displayed AHGS condition. Its threshold is $\tau_p=M_{p,0}/M_{p,1}=\delta/2$. Before the stopping test holds, the gradient norm exceeds $\delta>\tau_p$, so all such iterates are far.

On the affine corridor all derivatives of order at least two vanish and
\[
  L_k=\frac{\delta}{2}+2\delta=\frac{5\delta}{2}.
\]
The exact model minimizer is positive and its first-order condition gives
\[
  2\delta
  =
  \frac{(2p+1)L_k}{p!}h_k^p,
  \qquad\text{hence}\qquad
  h_k=h_p,
\]
independently of $\delta$. The first point strictly beyond $R_\delta$ is reached after $\lfloor R_\delta/h_p\rfloor+1$ steps. The remaining objective gap is at most $2\delta w_p$. Since $L_k\le5\delta/2$ everywhere, each further step with $\gamma_{k+1}>\delta$ decreases the objective by at least $c_p(2/5)^{1/p}\delta$ by \eqref{eq:one-step}. Thus at most $1+2w_p(5/2)^{1/p}/c_p$ further steps are needed, including the final crossing.
\end{proof}

\subsection{A near-corridor family and exponent attainability}
\label{app:near-corridor}

The same construction can isolate the near regime. For
$\delta\in(0,1/2)$, retain $R_\delta=(2\delta)^{-1}$ and the polynomial $q_p$
above, but use the transition width
\[
  \widetilde w_{p,\delta}:=(2\delta\chi_p)^{1/p}.
\]
Define $\psi_{\delta,p}$ by $\psi'_{\delta,p}(x)=-2\delta$ for
$x\le R_\delta$, by
\[
  \psi'_{\delta,p}(x)
  =
  -2\delta q_p\!\left(
    \frac{x-R_\delta}{\widetilde w_{p,\delta}}
  \right)
\]
on the transition interval, and by zero on the final flat ray. Choose the
additive constant so that the minimum value is zero.

\Needspace{17\baselineskip}
\begin{proposition}[Near-corridor attainability]
\label{prop:near-corridor}
For every $p\ge1$, $\psi_{\delta,p}$ is $C^{p+1}$, bounded below, and satisfies
$\AHGS(p,1,1,1)$. Run the exact order-$p$ method from zero with
$\kappa=2p+1$ and stop when $|\psi'_{\delta,p}(x_k)|\le\delta$. Every
pre-stopping iterate is near and
\[
  N_\delta
  =
  \widetilde c_p\,
  \delta^{-(p+1)/p}(1+o(1)),
  \qquad
  \widetilde c_p
  :=
  \frac{1}{2}
  \left(\frac{2p!}{2p+1}\right)^{-1/p}.
\]
Thus the near exponent $(p+1)/p$ is asymptotically attained at every order.
\end{proposition}

\begin{proof}
The transition scaling gives
\[
  |\psi_{\delta,p}^{(p+1)}(x)|
  \le
  \frac{2\delta\chi_p}{\widetilde w_{p,\delta}^{\,p}}
  =1,
\]
so the displayed AHGS condition holds. Its threshold is one, while the
gradient norm never exceeds $2\delta<1$. Thus all iterates are near.
On the affine corridor $L_k=1+2\delta$, and the exact model condition gives
\[
  h_{\delta,p}
  =
  \left(
    \frac{2\delta p!}{(2p+1)(1+2\delta)}
  \right)^{1/p}.
\]
The first point beyond $R_\delta$ is reached after $\lfloor R_\delta/h_{\delta,p}\rfloor+1$ steps, where $R_\delta/h_{\delta,p}=\widetilde c_p\delta^{-(p+1)/p}(1+2\delta)^{1/p}$.
At the first point beyond the corridor the gap is at most $2\delta\widetilde w_{p,\delta}=O_p(\delta^{1+1/p})$. Every subsequent step whose endpoint still fails the stopping test decreases the objective by at least $c_p2^{-1/p}\delta^{1+1/p}$ by \eqref{eq:one-step}. Hence only $O_p(1)$ further steps are required, including the final crossing.
\end{proof}

\subsection{Degenerate cases and conventions}
\label{app:degenerate}

Assume $f^\star>-\infty$. If $M_{p,1}=0$, then $L_k\equiv M_{p,0}$ and there is no far/near split. The one-step estimate immediately gives the classical tensor stationarity bound
\[
  \min_{1\le i\le N}\gamma_i
  \le
  \left[\frac{M_{p,0}^{1/p}(f(x_0)-f^\star)}{c_pN}\right]^{p/(p+1)}.
\]
Under the assumptions of Theorem~\ref{thm:convex-fallback}, the objective gap is $O(M_{p,0}D^{p+1}/N^p)$.

If $\alpha=0$ and $M_{p,1}>0$, then $L_p(x)=M_{p,0}+M_{p,1}$ is again constant along the trajectory. Thus the meaningful regime decomposition requires $M_{p,1}>0$ and $\alpha>0$. This is why the threshold $\tau_p$ is introduced only in that case.

By the convention of Section~\ref{sec:switching-geometry}, boundary points
with $\gamma_k=\tau_p$ belong to the near regime. Hence the far and near sets
are disjoint, maximal blocks are uniquely defined, and the displayed bounds
remain unchanged.

\subsection{Summary of assumptions and rates}\label{app:comparison-table}
\label{app:summary-map}
\begin{table}[H]
\centering
\small
\begin{tabular}{@{}P{0.20\linewidth}P{0.24\linewidth}P{0.28\linewidth}P{0.18\linewidth}@{}}
\toprule
Ingredient & Classical analogue & AHGS result & Role \\
\midrule
Smoothness assumption & constant Lipschitz $p$-th derivative $L$ & anchored coefficient $M_{p,0}+M_{p,1}\norm{\nabla f(x)}^\alpha$ & localizes regularization along the trajectory \\
One-step estimate & $L^{-1/p}\gamma_{k+1}^{(p+1)/p}$ & $L_k^{-1/p}\gamma_{k+1}^{(p+1)/p}$ & creates mixed $\gamma_{k+1}/\gamma_k$ ratio \\
Far stationarity & no separated phase & $O(\varepsilon^{-(p+1-\alpha)/p})$ & becomes $O(\varepsilon^{-1})$ for $\alpha=1$ \\
Near stationarity & global tensor exponent & $O(\varepsilon^{-(p+1)/p})$ & uses the constant term $M_{p,0}$ \\
Switching & not applicable & finite near-to-far exits & makes the phase picture global \\
Convex values & $O(LD^{p+1}/N^p)$ & global fallback plus far-block contraction & separates transient and final regimes \\
Examples & global smooth test classes & exponential tubes, ridge models, localized finite-dimensional classes & gives local certificates \\
\bottomrule
\end{tabular}
\caption{Smooth tensor bounds for accepted steps. Stationarity rows show the leading powers of $\varepsilon$ on uninterrupted blocks, omitting problem and method constants and the far endpoint logarithm. The regime rows require $M_{p,1}>0$ and $\alpha>0$.}
\label{tab:summary}
\end{table}

\section{H\"older-AHGS extension}
\label{app:holder-ahgs}

Fix an integer $p\ge1$, $\nu\in(0,1]$, $M_{p,0}>0$, $M_{p,1}\ge0$ and $\alpha\in[0,1]$, with $0^0=1$. Let $f\in C^p(\R^d)$ with $f^\star=\inf f>-\infty$. Assume that for every $x,s\in\R^d$,
\begin{equation}
  \label{eq:holder-ahgs}
  \norm{\Df^pf(x+\tau s)-\Df^pf(x)}
  \le
  \tau^\nu
  \bigl(M_{p,0}+M_{p,1}\norm{\nabla f(x)}^\alpha\bigr)
  \norm{s}^{\nu},
  \qquad \tau\in[0,1].
\end{equation}
Write $L_p(x)=M_{p,0}+M_{p,1}\norm{\nabla f(x)}^\alpha$ and
$q:=p+\nu-1$. The integral remainder formula gives
\begin{equation}
  \label{eq:holder-remainders}
  \begin{aligned}
  |f(x+s)-T_p(x;s)| &\le
  \frac{\Gamma(\nu+1)}{\Gamma(p+\nu+1)}
  L_p(x)\norm{s}^{p+\nu},\\
  \norm{\nabla f(x+s)-\nabla_sT_p(x;s)} &\le
  \frac{\Gamma(\nu+1)}{\Gamma(p+\nu)}
  L_p(x)\norm{s}^{p+\nu-1}.
  \end{aligned}
\end{equation}
The constants reduce to $1/(p+1)!$ and $1/p!$ when $\nu=1$.

Set $L_k=L_p(x_k)$. Since $p+\nu>p$, the following model is coercive and attains a global minimum.
\begin{equation}
  \label{eq:holder-model}
  \Omega_{k,\nu}(h)
  :=
  T_p(x_k;h)
  +\kappa L_k
  \frac{\Gamma(\nu+1)}{\Gamma(p+\nu+1)}
  \norm{h}^{p+\nu},
  \qquad \kappa>1.
\end{equation}

\begin{proposition}[H\"older phase exponents and switching]
\label{prop:holder-phases}
Let $h_k$ globally minimize \eqref{eq:holder-model}. Then the accepted-step
interface becomes
\[
  f(x_k)-f(x_{k+1})\ge a_{p,\nu}L_kr_k^{q+1},
  \qquad
  \gamma_{k+1}\le b_{p,\nu}L_kr_k^q,
\]
where
\[
  a_{p,\nu}
  =(\kappa-1)\frac{\Gamma(\nu+1)}{\Gamma(p+\nu+1)},
  \qquad
  b_{p,\nu}
  =(\kappa+1)\frac{\Gamma(\nu+1)}{\Gamma(p+\nu)}.
\]
With
$c_{p,\nu}:=a_{p,\nu}b_{p,\nu}^{-(q+1)/q}$, one has
\begin{equation}
  \label{eq:holder-one-step}
  f(x_k)-f(x_{k+1})
  \ge
  c_{p,\nu}L_k^{-1/q}\gamma_{k+1}^{(q+1)/q}.
\end{equation}
The derivative of $\log c_{p,\nu}(\kappa)$ equals
$(2q+1-\kappa)/(q(\kappa^2-1))$, so $c_{p,\nu}$ is maximized at
$\kappa_\star=2q+1$.

For $M_{p,1}>0$ and $\alpha>0$, use the same disjoint convention
\[
  \text{\rm far: }\gamma_k>\tau_p,
  \qquad
  \text{\rm near: }\gamma_k\le\tau_p,
  \qquad
  \tau_p=\left(\frac{M_{p,0}}{M_{p,1}}\right)^{1/\alpha}.
\]
On an uninterrupted far block, the leading stationarity complexity is
\[
  O\!\left(
  M_{p,1}^{1/q}(f(x_{\rm start})-f^\star)
  \varepsilon^{-\frac{p+\nu-\alpha}{p+\nu-1}}
  \right),
\]
up to the logarithmic endpoint term in \eqref{eq:holder-far-complexity}.
On an uninterrupted near block it is
\[
  O\!\left(
  M_{p,0}^{1/q}(f(x_{\rm start})-f^\star)
  \varepsilon^{-\frac{p+\nu}{p+\nu-1}}
  \right).
\]
Moreover,
\[
  \sum_{k=0}^{\infty}r_k^{p+\nu}
  \le
  \frac{f(x_0)-f^\star}{a_{p,\nu}M_{p,0}},
\]
and every near-to-far exit consumes more than
\[
  \left(
  \frac{\tau_p}{2b_{p,\nu}M_{p,0}}
  \right)^{\frac{p+\nu}{p+\nu-1}}
\]
of this budget. Hence the number of exits is finite. In particular,
$\alpha=1$ again gives the universal far exponent $1$, while $\nu=1$
recovers the smooth AHGS theory.
\end{proposition}

\begin{proof}
In the function remainder, \eqref{eq:holder-ahgs} leaves the beta integral
\[
  \frac{1}{(p-1)!}\int_0^1
  t^\nu(1-t)^{p-1}\,dt
  =
  \frac{\Gamma(\nu+1)}{\Gamma(p+\nu+1)}.
\]
For $p\ge2$ the gradient remainder uses
$\mathrm{B}(\nu+1,p-1)/(p-2)!$, giving the second constant in
\eqref{eq:holder-remainders}. For $p=1$ it follows directly from
\eqref{eq:holder-ahgs}.

Since $h_k$ minimizes \eqref{eq:holder-model},
$\Omega_{k,\nu}(h_k)\le\Omega_{k,\nu}(0)=f(x_k)$. Combining this inequality
with the function remainder gives
\[
  f(x_k)-f(x_{k+1})
  \ge
  (\kappa-1)
  \frac{\Gamma(\nu+1)}{\Gamma(p+\nu+1)}
  L_kr_k^{p+\nu}
  =a_{p,\nu}L_kr_k^{q+1}.
\]
With $r_k^{q-1}h_k$ defined as zero at $h_k=0$ by continuity ($q>0$), the first-order condition is
\[
  \nabla_hT_p(x_k;h_k)
  +\kappa L_k\frac{\Gamma(\nu+1)}{\Gamma(p+\nu)}
  r_k^{q-1}h_k=0.
\]
The gradient remainder therefore yields
\[
  \gamma_{k+1}
  \le
  (1+\kappa)L_k
  \frac{\Gamma(\nu+1)}{\Gamma(p+\nu)}
  r_k^q
  =b_{p,\nu}L_kr_k^q.
\]
Eliminating $r_k$ between the two interface inequalities proves
\eqref{eq:holder-one-step}.

On a far block, \eqref{eq:holder-one-step} contains
\[
  \frac{\gamma_{k+1}^{(q+1)/q}}{\gamma_k^{\alpha/q}}
  =
  \gamma_{k+1}^{(q+1-\alpha)/q}
  \left(\frac{\gamma_{k+1}}{\gamma_k}\right)^{\alpha/q}.
\]
The AM--GM product-ratio argument from Theorem~\ref{thm:far} yields exponent
$(q+1-\alpha)/q$. On a near block, $L_k\le2M_{p,0}$ gives exponent
$(q+1)/q$. Finally, summing the decrease interface gives the global
$(q+1)$-power step budget, while
$\gamma_{k+1}>\tau_p$ at an exit and the gradient interface give the stated
exit cost. The switching proof is then identical to
Theorem~\ref{thm:switching}.
\end{proof}

\subsection{Expanded H\"older phase calculus}
\label{app:holder-expanded}

For the regime bounds assume $M_{p,1}>0$ and $\alpha>0$. Write $\Delta_s=f(x_s)-f^\star$ and reindex the first point of a far block as $x_0$. For $N\ge1$ consecutive far steps, $k=0,\ldots,N-1$, we have
$L_k\le2M_{p,1}\gamma_k^\alpha$, so \eqref{eq:holder-one-step} gives
\begin{equation}
  \label{eq:holder-far-decrease}
  f(x_k)-f(x_{k+1})
  \ge
  \frac{c_{p,\nu}}{(2M_{p,1})^{1/q}}
  \frac{\gamma_{k+1}^{(q+1)/q}}{\gamma_k^{\alpha/q}}.
\end{equation}
Let $\underline\gamma_N:=\min_{1\le i\le N}\gamma_i$. If $\gamma_N=0$, this minimum is zero. If $\gamma_N>0$,
then
\[
  \frac{\gamma_{k+1}^{(q+1)/q}}{\gamma_k^{\alpha/q}}
  \ge
  \underline\gamma_N^{(q+1-\alpha)/q}
  \left(\frac{\gamma_{k+1}}{\gamma_k}\right)^{\alpha/q}.
\]
Summation followed by AM--GM yields
\[
  \Delta_0
  \ge
  \frac{c_{p,\nu}N}{(2M_{p,1})^{1/q}}
  \underline\gamma_N^{(q+1-\alpha)/q}
  \left(\frac{\gamma_N}{\gamma_0}\right)^{\alpha/(qN)}.
\]
Consequently,
\begin{equation}
  \label{eq:holder-far-min}
  \underline\gamma_N
  \le
  \left[
    \frac{(2M_{p,1})^{1/q}\Delta_0}{c_{p,\nu}N}
    \left(\frac{\gamma_0}{\gamma_N}\right)^{\alpha/(qN)}
  \right]^{q/(q+1-\alpha)}.
\end{equation}
If $\gamma_i\ge\varepsilon>0$ for $0\le i\le N$, the same
$e^{-t}\ge1-t$ step as in Theorem~\ref{thm:far} gives the explicit bound
\begin{equation}
  \label{eq:holder-far-complexity}
  N
  \le
  \frac{(2M_{p,1})^{1/q}\Delta_0}
       {c_{p,\nu}\varepsilon^{(q+1-\alpha)/q}}
  +\frac{\alpha}{q}\log\frac{\gamma_0}{\varepsilon}.
\end{equation}

On a near block beginning at $k_0$, $L_k\le2M_{p,0}$. Hence
\[
  f(x_k)-f(x_{k+1})
  \ge
  \frac{c_{p,\nu}}{(2M_{p,0})^{1/q}}
  \gamma_{k+1}^{(q+1)/q},
\]
and summation gives
\begin{equation}
  \label{eq:holder-near-complexity}
  \min_{k_0+1\le i\le k_0+N}\gamma_i
  \le
  \left[
    \frac{(2M_{p,0})^{1/q}(f(x_{k_0})-f^\star)}
         {c_{p,\nu}N}
  \right]^{q/(q+1)}.
\end{equation}
Thus, if $\gamma_i\ge\varepsilon>0$ for $k_0+1\le i\le k_0+N$, the number of near steps is at most
\[
  \frac{(2M_{p,0})^{1/q}(f(x_{k_0})-f^\star)}
       {c_{p,\nu}\varepsilon^{(q+1)/q}}.
\]
Return now to the original indexing, allowing also $M_{p,1}=0$ or $\alpha=0$. If $\bar L_0:=\sup_{f(x)\le f(x_0)}L_p(x)<\infty$, the same telescoping
argument gives the global fallback
\[
  T_\varepsilon
  \le
  1+\left\lfloor
  \frac{\bar L_0^{1/q}(f(x_0)-f^\star)}
       {c_{p,\nu}\varepsilon^{(q+1)/q}}
  \right\rfloor.
\]

When the split is defined, a near-to-far exit satisfies
$\tau_p<\gamma_{k+1}\le2b_{p,\nu}M_{p,0}r_k^q$, while
\[
  \sum_{k=0}^\infty r_k^{q+1}
  \le\frac{f(x_0)-f^\star}{a_{p,\nu}M_{p,0}}.
\]
Therefore the exit count obeys the explicit H\"older switching bound
\begin{equation}
  \label{eq:holder-switching-count}
  |S_{\rm out}|
  \le
  \frac{f(x_0)-f^\star}{a_{p,\nu}M_{p,0}}
  \left(\frac{2b_{p,\nu}M_{p,0}}{\tau_p}\right)^{(q+1)/q}.
\end{equation}
Equations~\eqref{eq:holder-far-complexity},
\eqref{eq:holder-near-complexity}, and
\eqref{eq:holder-switching-count} reduce exactly to the smooth formulas when
$\nu=1$.

\subsection{Certified H\"older corridor families}
\label{app:holder-corridors}

Extend $q_p$ from Appendix~\ref{app:far-corridor} by one on the left and zero on the right, and call the extension $Q_p$. The endpoint conditions give $Q_p\in C^p(\R)$. Since $Q_p^{(p-1)}$ is bounded and Lipschitz, choose any fixed finite upper bound
\[
  H_{p,\nu}\ge [Q_p^{(p-1)}]_{C^{0,\nu}(\R)}>0,
  \qquad
  R_\delta=\frac{1}{2\delta}.
\]
The experiments use the bound in Appendix~\ref{app:holder-reproduction}.
For a width $w_\delta>0$, define a one-dimensional objective, up to the
additive constant making its flat minimum zero, by
\begin{equation}
  \label{eq:holder-corridor-gradient}
  \phi'_{\delta,p,\nu}(x)
  :=
  -2\delta\,
  Q_p\!\left(\frac{x-R_\delta}{w_\delta}\right).
\end{equation}
Then $\phi_{\delta,p,\nu}$ is bounded below and belongs to $C^{p+1}(\R)$. Differentiation $p-1$ more times contributes $w_\delta^{-(p-1)}$ and the H\"older seminorm contributes $w_\delta^{-\nu}$, giving
\[
  [\phi_{\delta,p,\nu}^{(p)}]_{C^{0,\nu}}
  \le
  \frac{2\delta H_{p,\nu}}{w_\delta^{p+\nu-1}}.
\]

\begin{proposition}[Attainability of both H\"older exponents]
\label{prop:holder-corridors}
For $0<\delta<1/2$, start at $x_0=0$, let $N_\delta$ be the first index with
$|\phi'_{\delta,p,\nu}(x_k)|\le\delta$, and use the exact model
\eqref{eq:holder-model} with $\kappa=2q+1$.

For the near family, take $M_{p,0}=M_{p,1}=1$, $\alpha=1$, and
\[
  w_\delta=(2\delta H_{p,\nu})^{1/q}.
\]
Every pre-stopping iterate is near and
\[
  N_\delta
  =
  C^{\rm near}_{p,\nu}
  \delta^{-(p+\nu)/(p+\nu-1)}(1+o(1)),
  \quad
  C^{\rm near}_{p,\nu}
  :=
  \frac12
  \left[
    \frac{\kappa\Gamma(\nu+1)}{2\Gamma(p+\nu)}
  \right]^{1/q}.
\]

For the far family, fix $\alpha\in(0,1]$, take $M_{p,1}=1$,
$M_{p,0}=(\delta/2)^\alpha$, and set
\[
  w_\delta
  =
  \left(\frac{2\delta H_{p,\nu}}{M_{p,0}}\right)^{1/q}.
\]
Every pre-stopping iterate is far and
\[
  N_\delta
  =
  C^{\rm far}_{p,\nu,\alpha}
  \delta^{-(p+\nu-\alpha)/(p+\nu-1)}(1+o(1)),
\]
\[
  C^{\rm far}_{p,\nu,\alpha}
  :=
  \frac12
  \left[
    \frac{\kappa(2^{-\alpha}+2^\alpha)\Gamma(\nu+1)}
         {2\Gamma(p+\nu)}
  \right]^{1/q}.
\]
\end{proposition}

\begin{proof}
The chosen widths make the global H\"older seminorm of
$\phi_{\delta,p,\nu}^{(p)}$ no larger than $M_{p,0}$, which is stronger than
\eqref{eq:holder-ahgs}. On the constant-gradient corridor,
$|\phi'|=2\delta$ and all higher Taylor coefficients vanish. The exact positive
step on this corridor is
\[
  h_\delta
  =
  \left[
    \frac{2\delta\Gamma(p+\nu)}
         {\kappa L_k\Gamma(\nu+1)}
  \right]^{1/q}.
\]
For the near family, $L_k=1+2\delta$, so
$h_\delta\sim
[2\Gamma(p+\nu)/(\kappa\Gamma(\nu+1))]^{1/q}\delta^{1/q}$.
The first point beyond the corridor is reached after $\lfloor R_\delta/h_\delta\rfloor+1$ steps, giving the leading term for the near family.

For the far family,
$L_k=(2^{-\alpha}+2^\alpha)\delta^\alpha$, so
$R_\delta/h_\delta=C^{\rm far}_{p,\nu,\alpha}\delta^{-(q+1-\alpha)/q}$. The far threshold is
$\tau_p=M_{p,0}^{1/\alpha}=\delta/2$, whereas every pre-stopping gradient is
larger than $\delta$. In the near family, every gradient is at most
$2\delta<1=\tau_p$.

Finally, after crossing the affine corridor, the remaining gap is at most $2\delta w_\delta$. Set $s=0$ for the near construction and $s=\alpha$ for the far construction. Everywhere $L_k=O(\delta^s)$ and $w_\delta=O(\delta^{(1-s)/q})$. Each subsequent step with a nonterminal endpoint decreases the objective by at least a constant times $\delta^{(q+1-s)/q}$ by Proposition~\ref{prop:holder-phases}. The remaining gap has this same upper order, so only $O_{p,\nu,\alpha}(1)$ more steps are possible for fixed $H_{p,\nu}$.
\end{proof}

Both initial gaps are $1+O(\delta w_\delta)$. The far family varies $M_{p,0}$ with $\delta$. These constructions establish attainability for exact regularized steps on tolerance-indexed families.

\subsection{Numerical checks of the H\"older bounds}
\label{app:holder-numerics}

We run the corridor families for $p\in\{2,3,4\}$,
$\nu\in\{0.25,0.5,0.75,1\}$, and
$\delta=2^{-5},\ldots,2^{-16}$. Near runs use $\alpha=1$. Far runs use both
$\alpha=1/2$ and $\alpha=1$. We solve the scalar models numerically and cross-check the iteration counts by polynomial root enumeration as described in Appendix~\ref{app:holder-reproduction}. Across all
$432$ runs, every pre-stopping iterate has the claimed regime and every
computed H\"older certificate ratio is at most one up to roundoff ($10^{-12}$ tolerance). The largest absolute exponent error is approximately
$8.5\cdot10^{-4}$, the smallest $R^2$ is above $0.9999998$, and the largest relative error in the asymptotic constant is approximately $1.6\cdot10^{-4}$.

\begin{figure}[H]
  \centering
  \includegraphics[width=\linewidth]{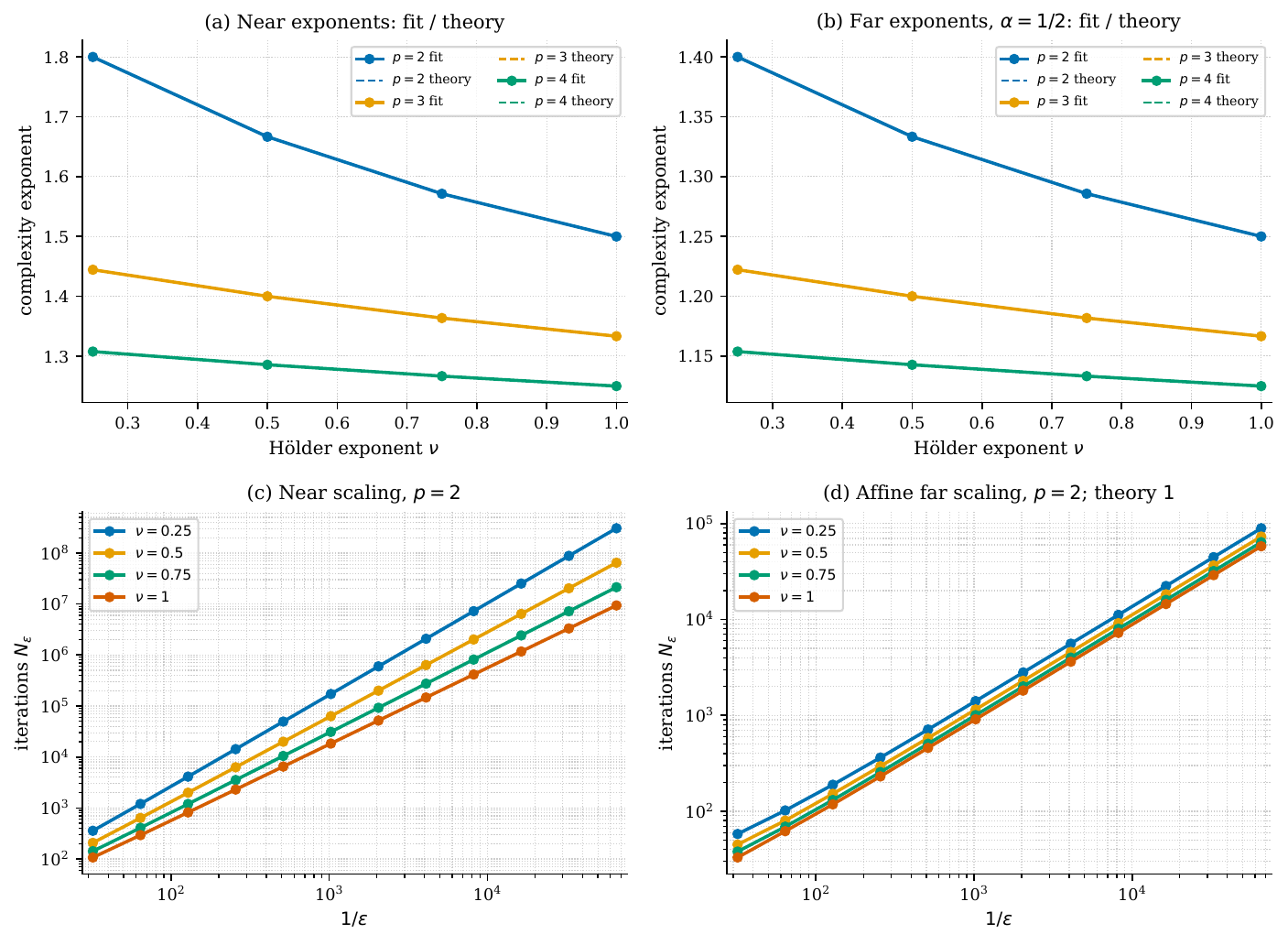}
  \caption{H\"older scaling. In (a) and (b), solid lines with markers show fitted exponents and dashed lines show the predictions for $p=2,3,4$. Panels (c) and (d) compare iteration counts across four values of $\nu$ for $p=2$. All affine far slopes are close to one.}
  \label{fig:holder-phase-scaling}
\end{figure}

\section{Robustness to inexactness}
\label{app:robust}
\subsection{Approximate tensor steps}
\label{app:approximate}

The results are stable under standard relative perturbations. Suppose that instead of \eqref{eq:interface-main}, accepted steps satisfy
\[
  f(x_k)-f(x_{k+1})\ge (1-\rho)a_pL_kr_k^{p+1},
  \qquad
  \gamma_{k+1}\le (1+\rho)b_pL_kr_k^p,
\]
for some $\rho\in[0,1)$. Then all conclusions based solely on the interface hold after replacing
\[
  c_p
  \quad\text{by}\quad
  c_p(\rho):=(1-\rho)a_p\bigl((1+\rho)b_p\bigr)^{-(p+1)/p}
\]
and replacing $(a_p,b_p)$ by $((1-\rho)a_p,(1+\rho)b_p)$ in every estimate that uses them, including the first convex step and the switching budget. Local order still requires the separate model stability argument. This form covers approximate model minimization and accepted adaptive regularization steps, provided the two interface inequalities are certified.

\subsection{Additive interface errors}
\label{app:additive-errors}
Suppose accepted steps satisfy
\[
  f(x_k)-f(x_{k+1})\ge a_pL_kr_k^{p+1}-\delta_k,
  \qquad
  \gamma_{k+1}\le b_pL_kr_k^p+e_k,
\]
where $\delta_k\ge0$, $\sum_k\delta_k<\infty$ and $0\le e_k\le \rho b_pL_kr_k^p$ for some $\rho\in[0,1)$. Define $F_k=f(x_k)+\sum_{i=k}^\infty\delta_i$. Then $F_k\ge f^\star$ and
\[
  F_k-F_{k+1}\ge a_pL_kr_k^{p+1},
  \qquad
  \gamma_{k+1}\le(1+\rho)b_pL_kr_k^p.
\]
Thus the nonconvex stationarity and switching proofs apply with $F_j-f^\star$ as the budget from index $j$ and $(1+\rho)b_p$ in place of $b_p$ throughout, including in $c_p$. In particular, the initial budget is $f(x_0)-f^\star+\sum_{k\ge0}\delta_k$. Since $f(x_k)\le F_k\le F_0$, the level-set bound \eqref{eq:global-stationarity-main} uses $G_\delta=\sup_{f(x)\le F_0}\|\nabla f(x)\|$ in place of $G_0$ and requires $G_\delta<\infty$. Appendix~\ref{app:detailed-far-proof} needs no such bound. Additive errors alone do not ensure monotonicity of $f(x_k)$ or the convex contraction estimates.

\section{Full numerical experiments and figures}
\label{app:full-numerics}
\subsection{Overview of the numerical experiments}
\label{app:full-experiments-overview}

The theory above is deterministic and asymptotic. The experiments below check distinct parts of the claim in controlled settings. Exact one-dimensional runs cover tensor orders $p=2,\ldots,6$. Two smooth tolerance-indexed families isolate the far and near exponents while certifying the regime of every pre-stopping iterate. Certified H\"older corridors additionally vary $(p,\nu,\alpha)$ and check both predicted exponent surfaces. Separate convex tests measure far-block geometric contraction, strongly convex near contraction, and local order-$p$ behavior. Certified or locally certified exponential objectives then test dimension and anisotropy. Finally, familiar noncertified stress tests use the local coefficient only as an adaptive modeling heuristic.

\paragraph{Cubic steps for diagonal and full Hessians.}
For the high-dimensional exponential tests we use $p=2$. Since the Hessian is diagonal, the exact cubic step can be computed from a scalar equation. If the cubic model uses coefficient $\sigma_k$, the optimality condition is
\[
  g_k+H_kh_k+\frac{\sigma_k}{2}\norm{h_k}h_k=0.
\]
Writing $\lambda_k=(\sigma_k/2)\norm{h_k}$ gives
\[
  h_k(\lambda)=-(H_k+\lambda I)^{-1}g_k,
  \qquad
  \lambda=\frac{\sigma_k}{2}\norm{h_k(\lambda)}.
\]
The scalar equation is solved by bisection. The same scalar shift couples all coordinates. This computes the global minimizer to numerical precision.

\paragraph{Experiment 1. High-dimensional certified separable exponentials.}
We consider
\[
  f_d(x)=\sum_{i=1}^d(e^{x_i}-x_i-1),
  \qquad x_0=3\cdot\mathbf{1}.
\]
On the nonnegative orthant, $\nabla f_d(x)=e^x-\mathbf{1}$ and $\nabla^2 f_d(x)=\operatorname{Diag}(e^{x_i})$. For monotone nonnegative segments, the cubic coefficient is controlled by
\[
  L_k=1+\norm{\nabla f_d(x_k)}.
\]
We compare this local coefficient with the fixed conservative value $L_{\rm fix}=1+\norm{\nabla f_d(x_0)}$. The dimensions are $d\in\{10,50,200,1000\}$.

\begin{figure}[H]
  \centering
  \includegraphics[width=\linewidth]{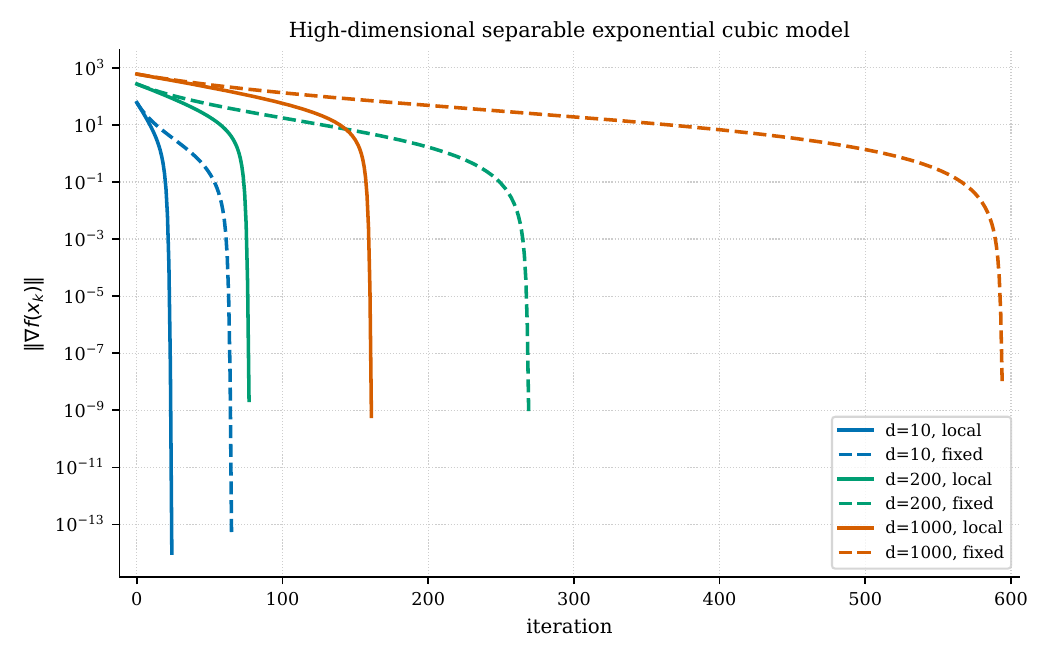}
  \caption{High-dimensional separable exponential objective. Solid curves use the local AHGS coefficient. Dashed curves use the fixed coefficient from the initial point.}
  \label{fig:highdim-gradients}
\end{figure}

Figure~\ref{fig:highdim-gradients} shows the gradient decay for representative dimensions. The local coefficient reduces as the trajectory moves toward the origin, while the fixed coefficient remains tied to the initial large-gradient region. The difference grows with dimension because $L_{\rm fix}$ scales with the initial gradient norm.

\begin{figure}[H]
  \centering
  \includegraphics[width=\linewidth]{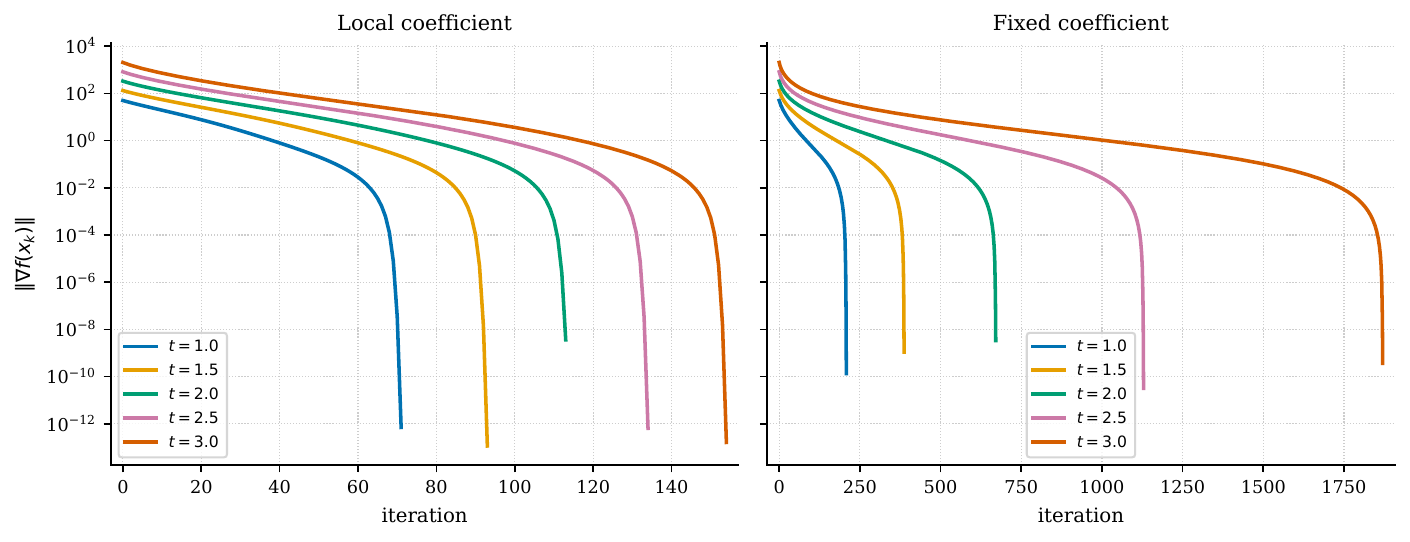}
  \caption{Anisotropic exponential model in dimension $100$. Each panel contains five initial scales. The two-panel layout separates local and fixed coefficients.}
  \label{fig:anisotropic}
\end{figure}

\paragraph{Experiment 2. Anisotropic exponential model in dimension 100.}
We next use
\[
  f(x)=\sum_{i=1}^{100}\alpha_i(e^{\beta_i x_i}-\beta_i x_i-1),
\]
where $\alpha_i\sim U[0.5,1.5]$ and $\beta_i\sim U[0.5,2]$ are fixed once. The local coefficient is
\[
  L_k=M_0+M_1\norm{\nabla f(x_k)},
  \qquad
  M_0=\max_i\alpha_i\beta_i^3,
  \quad
  M_1=\max_i\beta_i^2.
\]
This is a more heterogeneous version of Experiment 1. We run five initial scales
$x_0=t\cdot\mathbf{1}$ with $t\in\{1,1.5,2,2.5,3\}$. As shown in
Figure~\ref{fig:anisotropic}, the fixed coefficient becomes increasingly
overconservative, while the local coefficient adapts to the changing gradient scale.

\begin{figure}[H]
  \centering
  \includegraphics[width=\linewidth]{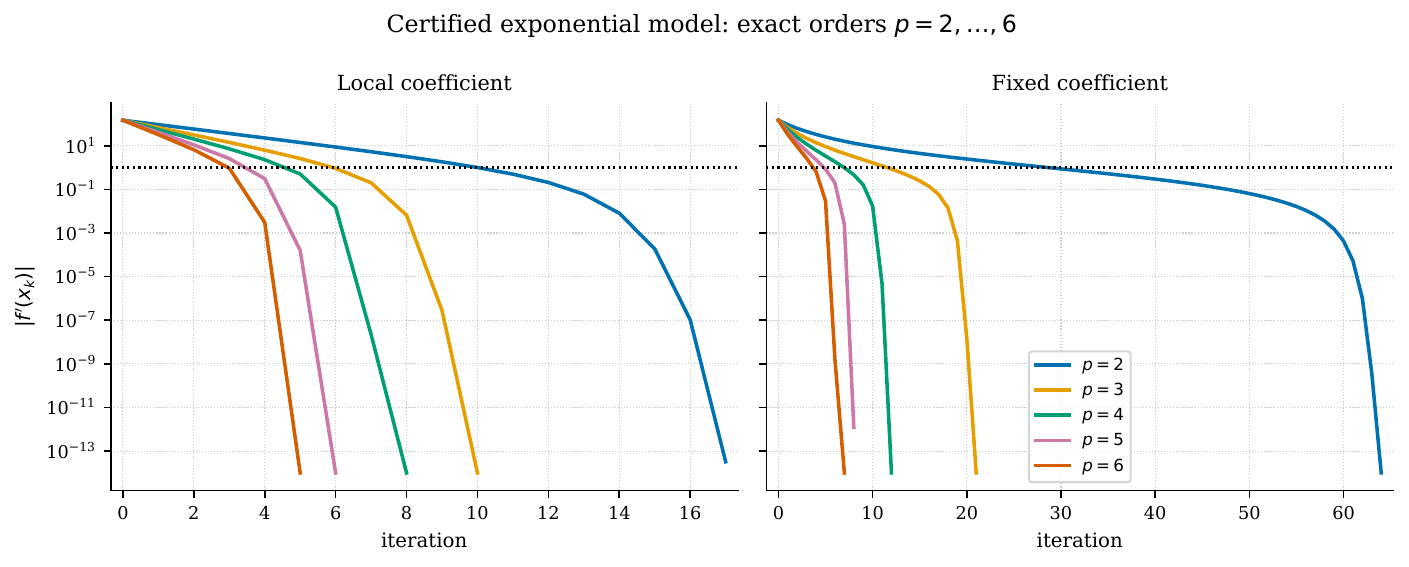}
  \caption{Exact regularized tensor steps of orders $p=2,\ldots,6$ on the certified exponential objective. The dotted line is the far/near threshold.}
  \label{fig:higher-order-main}
\end{figure}

\paragraph{Experiment 3. Exact higher-order comparison.}
We use the certified one-dimensional test
\[
  f(x)=e^x-x-1,
  \qquad x_0=5,
\]
and compare exact regularized Taylor steps of orders $p=2,\ldots,6$ with the local coefficient $L_k=1+|f'(x_k)|$ and the fixed coefficient $L_{\rm fix}=e^{x_0}$. Figure~\ref{fig:higher-order-main} reports the full traces. For every order, the scalar subproblem is solved globally rather than by a local nonlinear optimizer. All iterates remain on the certified nonnegative tube up to floating-point roundoff.

\begin{figure}[H]
  \centering
  \includegraphics[width=\linewidth]{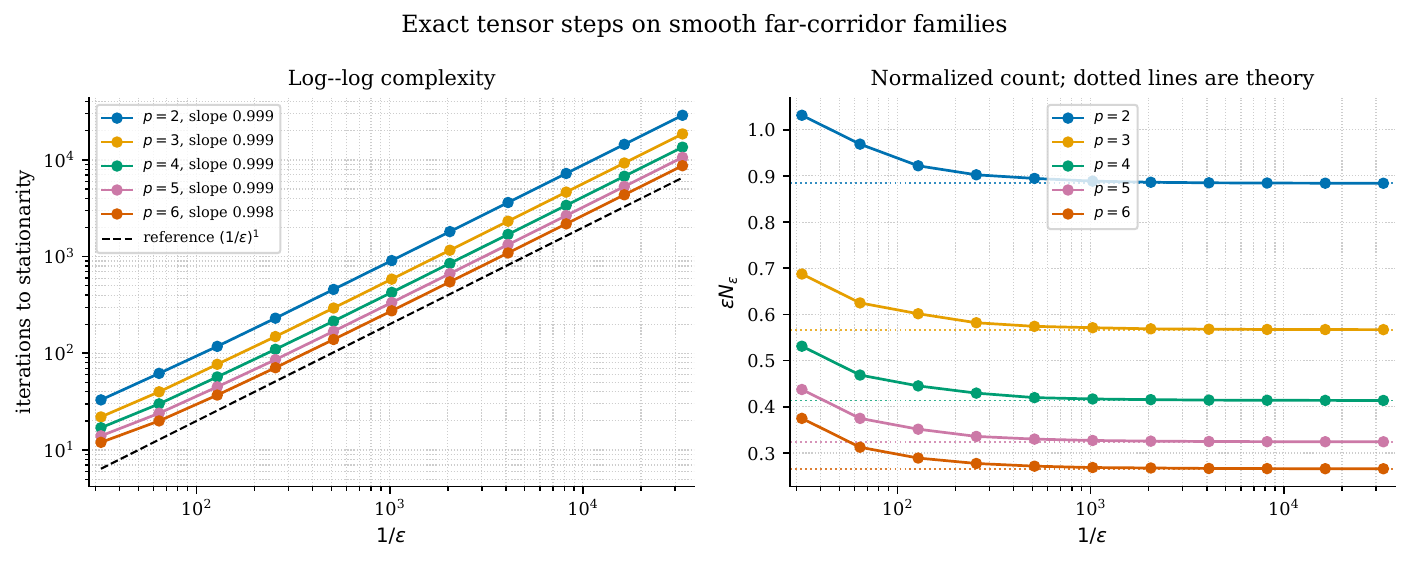}
  \caption{Far-corridor scaling. The dashed line on the left has slope one on log--log axes. The dotted lines on the right mark the limiting constants from Proposition~\ref{prop:far-corridor}.}
  \label{fig:far-scaling-main}
\end{figure}

\paragraph{Experiment 4. Inverse-tolerance far scaling.}
The objective family is the smooth construction in Appendix~\ref{app:far-corridor}. We run exact orders $p=2,\ldots,6$ for $\varepsilon=2^{-5},\ldots,2^{-15}$. For each run we record the iteration count and check $\gamma_k>\tau_p=\varepsilon/2$ before stopping. All $55$ runs pass. Figure~\ref{fig:far-scaling-main} shows counts and their normalizations. Table~\ref{tab:far-scaling-fits} reports the fitted exponents. The fixed exponential objective converges faster than these tolerance-indexed examples.

\begin{figure}[H]
  \centering
  \includegraphics[width=\linewidth]{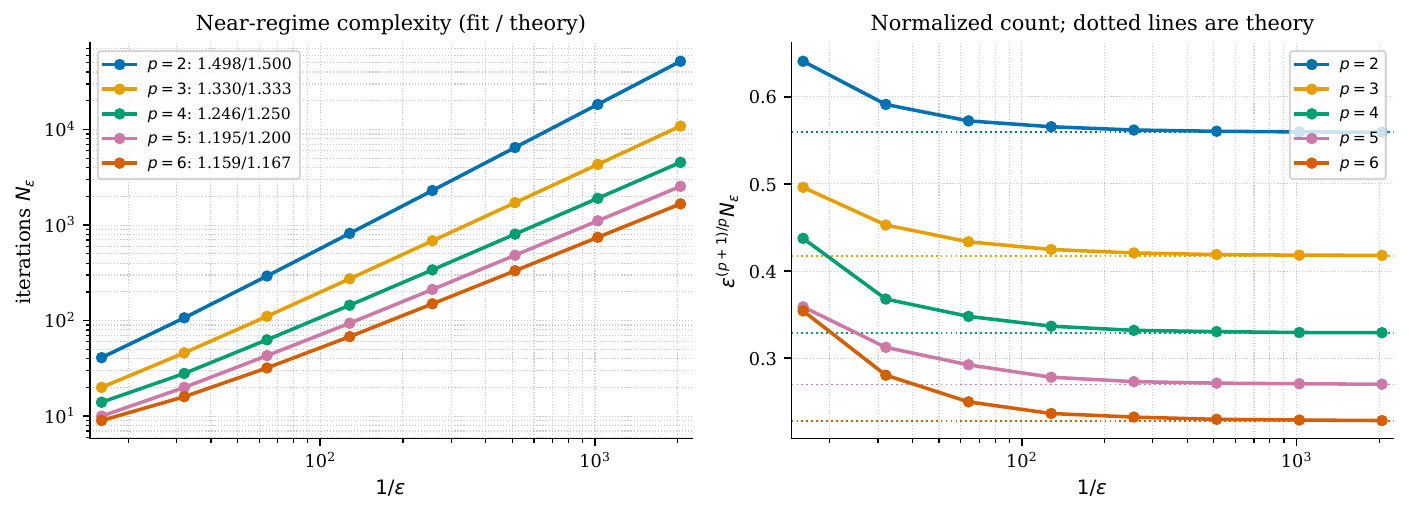}
  \caption{Near-corridor scaling. The left panel shows iteration counts and compares fitted and predicted exponents in the legend. The right panel compares normalized counts with the limiting constants (dotted lines) from
  Proposition~\ref{prop:near-corridor}.}
  \label{fig:near-scaling-app}
\end{figure}

\paragraph{Experiment 5. Near-regime tensor exponent.}
We instantiate Proposition~\ref{prop:near-corridor} for
$p=2,\ldots,6$ and $\varepsilon=2^{-4},\ldots,2^{-11}$.
All $40$ runs remain near before stopping. Figure~\ref{fig:near-scaling-app} shows the counts. Table~\ref{tab:near-scaling-fits} gives fitted exponents $1.498,1.330,1.246,1.195,1.159$, within $0.008$ of
the predictions $1.500,1.333,1.250,1.200,1.167$. At the smallest tolerance, the normalized counts agree with the predicted constants to relative error below $1.8\cdot10^{-3}$.

\begin{figure}[H]
  \centering
  \includegraphics[width=\linewidth]{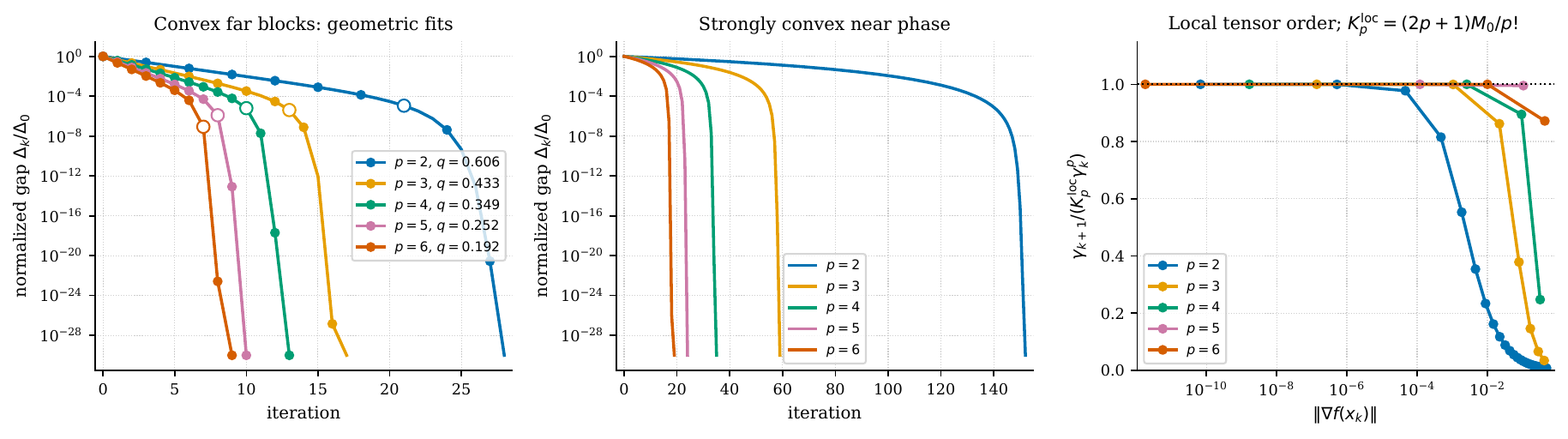}
  \caption{Convex phase diagnostics for $p=2,\ldots,6$. Open markers indicate
  far-to-near transitions in the left panel. The dotted line in the right panel marks the limiting ratio of one. This panel includes every step with $0<\gamma_k\le 0.5$ (Appendix~\ref{app:phase-protocol}).}
  \label{fig:convex-phases-app}
\end{figure}

\paragraph{Experiment 6. Convex and strongly convex phase diagnostics.}
Figure~\ref{fig:convex-phases-app} separates three effects. On the certified
convex exponential objective, every far prefix is geometrically contractive.
On a strongly convex quadratic with a conservative but valid near coefficient,
the objective gap contracts linearly before the local phase. Finally,
$\gamma_{k+1}/(K_p^{\mathrm{loc}}\gamma_k^p)$ approaches one, directly checking local
order-$p$ behavior for every tested order.

\paragraph{Experiment 7. H\"older-AHGS phase scaling.}
Proposition~\ref{prop:holder-corridors} is tested for
$p\in\{2,3,4\}$ and $\nu\in\{0.25,0.5,0.75,1\}$ on near corridors with $\alpha=1$ and
far corridors with $\alpha\in\{1/2,1\}$. Figure~\ref{fig:holder-phase-scaling}
illustrates the fits, with the full set in Table~\ref{tab:holder-fits}. The affine far exponent remains one for every
tested $(p,\nu)$, while the near and $\alpha=1/2$ far slopes track their
distinct theoretical curves. All regime and H\"older-seminorm certificates
are checked automatically.

\begin{figure}[H]
  \centering
  \includegraphics[width=\linewidth]{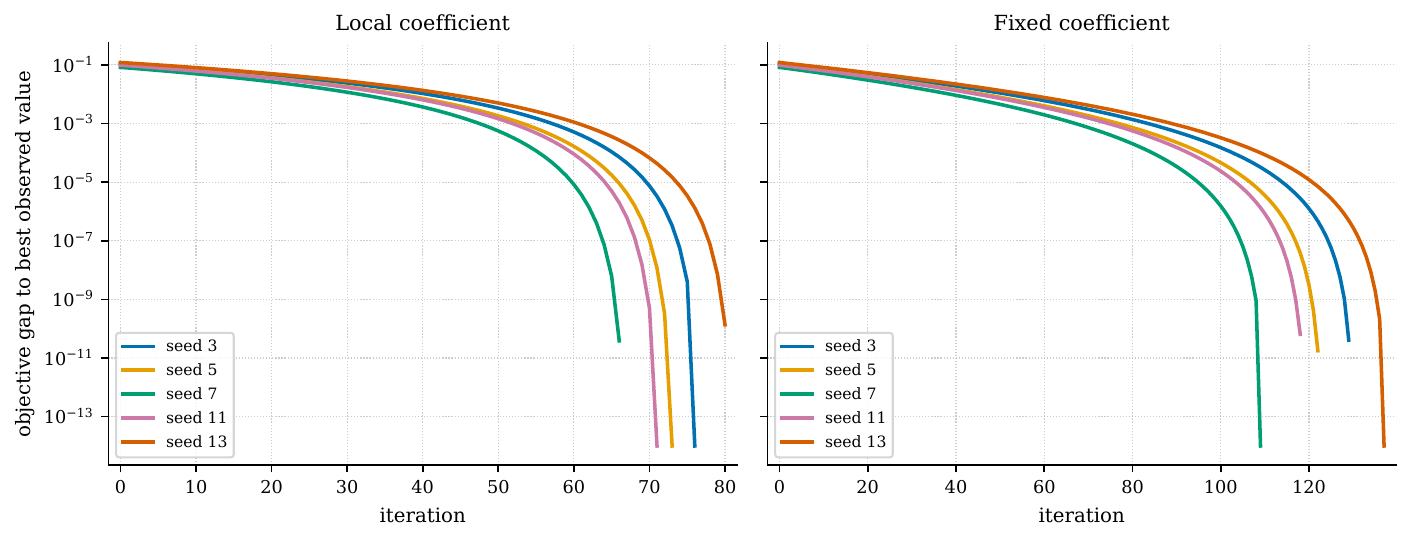}
  \caption{Synthetic logistic regression, $d=60$, five seeds. For each seed, $f_{\rm best}$ is the lowest objective value observed across both runs.}
  \label{fig:logistic-gap}
\end{figure}

\begin{figure}[H]
  \centering
  \includegraphics[width=\linewidth]{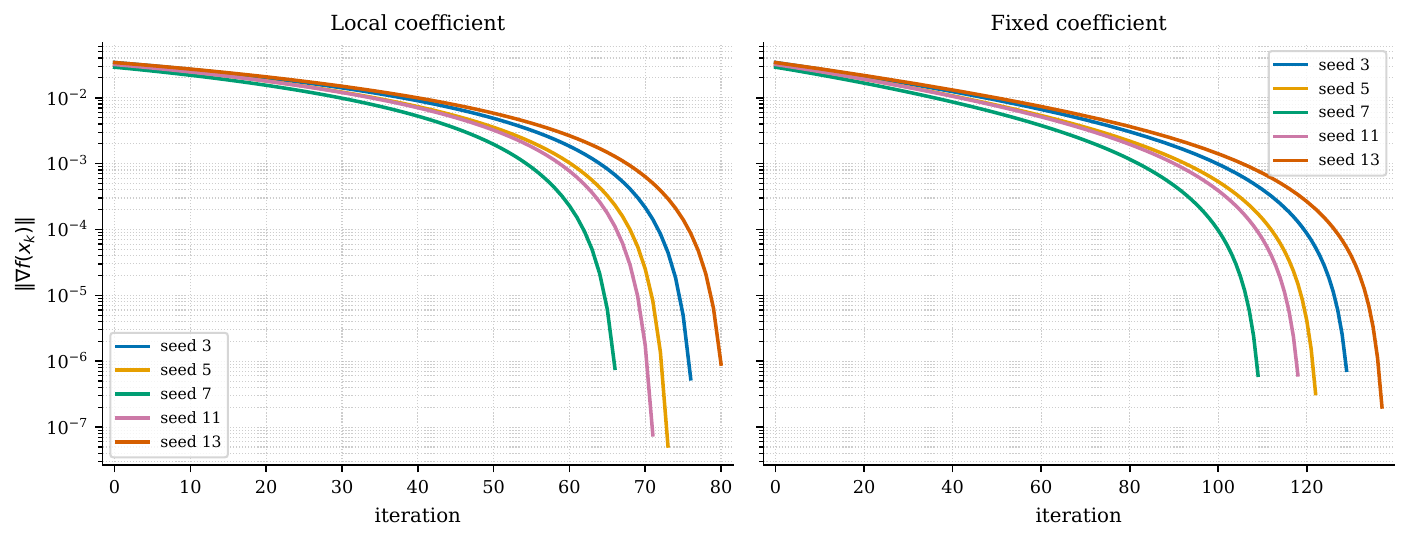}
  \caption{Synthetic logistic regression, $d=60$, five seeds. Gradient norm decay for local and fixed coefficients.}
  \label{fig:logistic-grad}
\end{figure}

\paragraph{Experiment 8. Synthetic logistic regression stress test.}
We generate binary logistic regression problems with $n=600$ samples and $d=60$ variables, normalized Gaussian features, five fixed seeds, and an $\ell_2$ regularization parameter $10^{-3}$. We compare cubic models with
\[
  L_k=0.1+20\norm{\nabla f(x_k)}
\]
and a fixed coefficient equal to this value at initialization. This stress test uses a heuristic local coefficient. Over the five seeds the median iteration counts to reach $\gamma_k\le 10^{-6}$ are $73$ (local) and $122$ (fixed). Figure~\ref{fig:logistic-gap} shows the objective gap to the best observed value, and Figure~\ref{fig:logistic-grad} shows the gradient norm.

\begin{figure}[H]
  \centering
  \includegraphics[width=\linewidth]{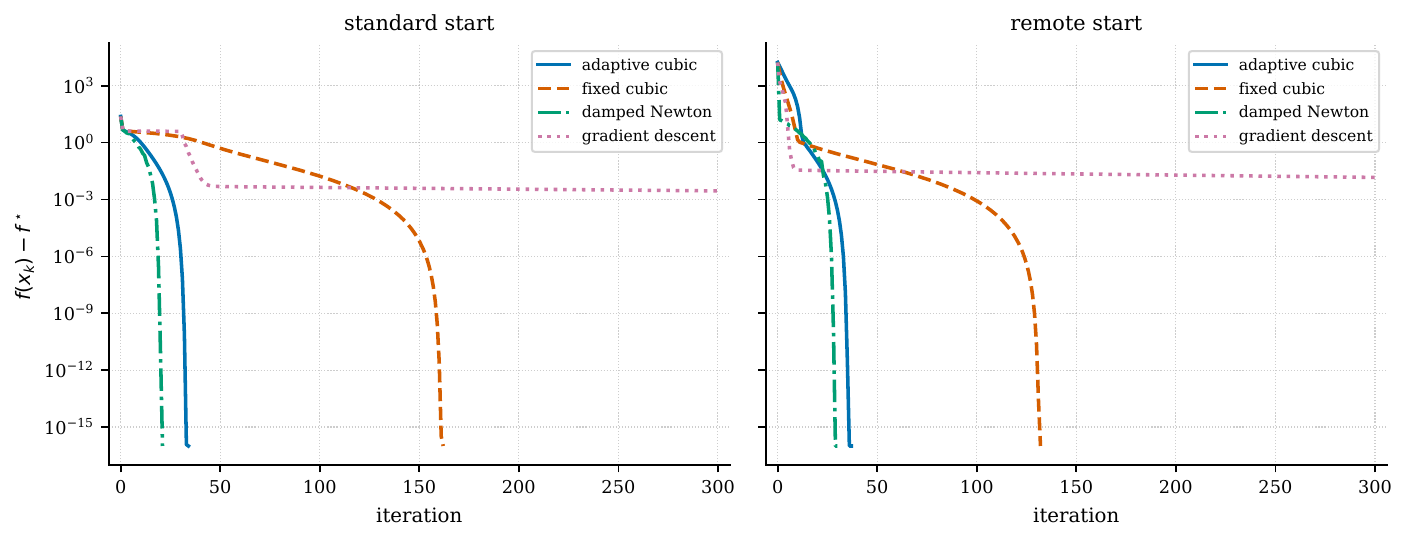}
  \caption{Rosenbrock gaps from two starts. Each panel compares adaptive cubic, fixed cubic, damped Newton, and gradient descent.}
  \label{fig:rosen-gap}
\end{figure}

\begin{figure}[H]
  \centering
  \includegraphics[width=\linewidth]{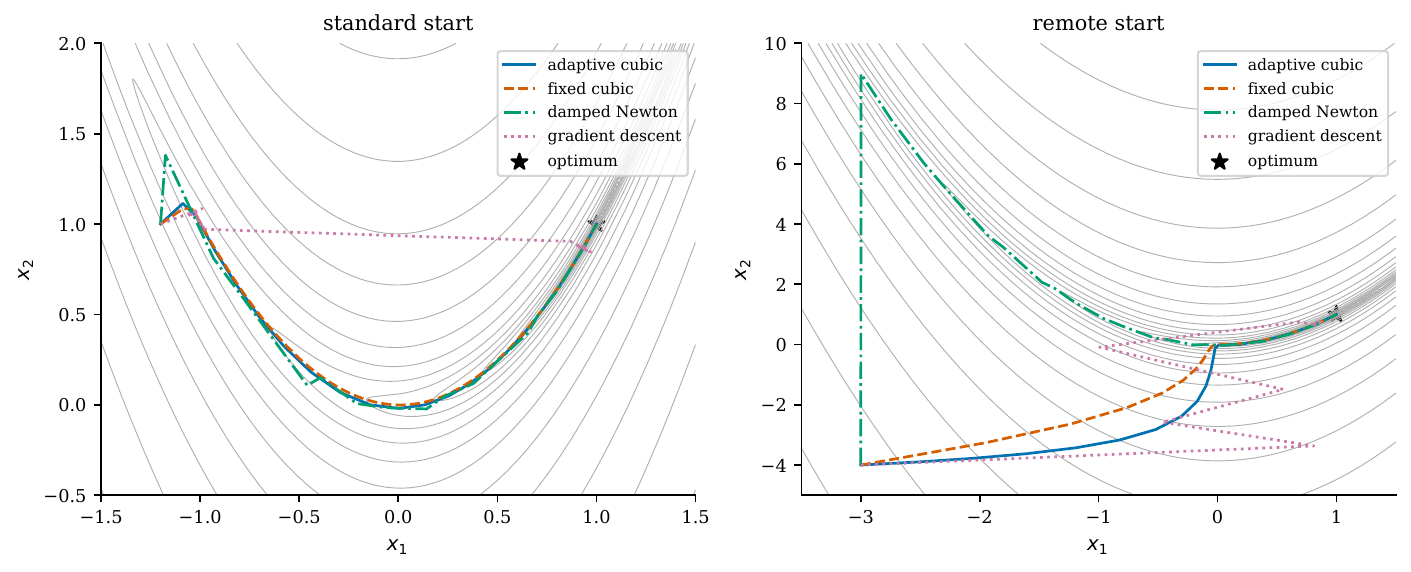}
  \caption{Rosenbrock trajectories from two starts. The star marks the unique minimizer $(1,1)$.}
  \label{fig:rosen-traj}
\end{figure}

\paragraph{Experiment 9. Rosenbrock stress test.}
Finally, we include the two-dimensional Rosenbrock function
\[
  f(x_1,x_2)=(1-x_1)^2+100(x_2-x_1^2)^2,
\]
initialized at $(-1.2,1)$ and $(-3,-4)$. We compare the adaptive cubic model
$L_k=10+\norm{\nabla f(x_k)}$, a conservative fixed cubic coefficient
$L_{\rm fix}=500$, safeguarded damped Newton, and gradient descent with line
search. This is not claimed as a certified global AHGS instance. It is included
because the Rosenbrock valley is a standard stress test for Newton-type
globalization. Figures~\ref{fig:rosen-gap} and~\ref{fig:rosen-traj} show the
resulting gaps and trajectories.

\begin{table}[H]
\centering
\small
\begin{tabular}{@{}llrrr@{}}
\toprule
Problem & coefficient & dimension & iterations & gradient norm $\gamma_k$ \\
\midrule
Separable exponential & local & 10 & 24 & $3.24\cdot10^{-15}$ \\
Separable exponential & fixed & 10 & 65 & $3.85\cdot10^{-14}$ \\
Separable exponential & local & 50 & 43 & $1.08\cdot10^{-11}$ \\
Separable exponential & fixed & 50 & 137 & $8.97\cdot10^{-9}$ \\
Separable exponential & local & 200 & 77 & $2.23\cdot10^{-9}$ \\
Separable exponential & fixed & 200 & 269 & $6.26\cdot10^{-10}$ \\
Separable exponential & local & 1000 & 161 & $6.19\cdot10^{-10}$ \\
Separable exponential & fixed & 1000 & 594 & $9.07\cdot10^{-9}$ \\
Anisotropic exponential & local & 100 & 113 & $3.62\cdot10^{-9}$ \\
Anisotropic exponential & fixed & 100 & 671 & $3.36\cdot10^{-9}$ \\
Logistic regression & local & 60 & 66 & $7.81\cdot10^{-7}$ \\
Logistic regression & fixed & 60 & 109 & $6.14\cdot10^{-7}$ \\
Rosenbrock & local & 2 & 33 & $3.51\cdot10^{-8}$ \\
Rosenbrock & fixed & 2 & 161 & $1.62\cdot10^{-8}$ \\
\bottomrule
\end{tabular}
\caption{First iterate with $\gamma_k\le10^{-8}$ for the exponential models and $\gamma_k\le10^{-6}$ for the stress tests. We report $t=2$ for the anisotropic model, seed $7$ for logistic regression and the standard start for Rosenbrock. All cubic models use $\kappa=5$.}
\label{tab:experiments-v3}
\end{table}

\begin{figure}[H]
  \centering
  \includegraphics[width=\linewidth]{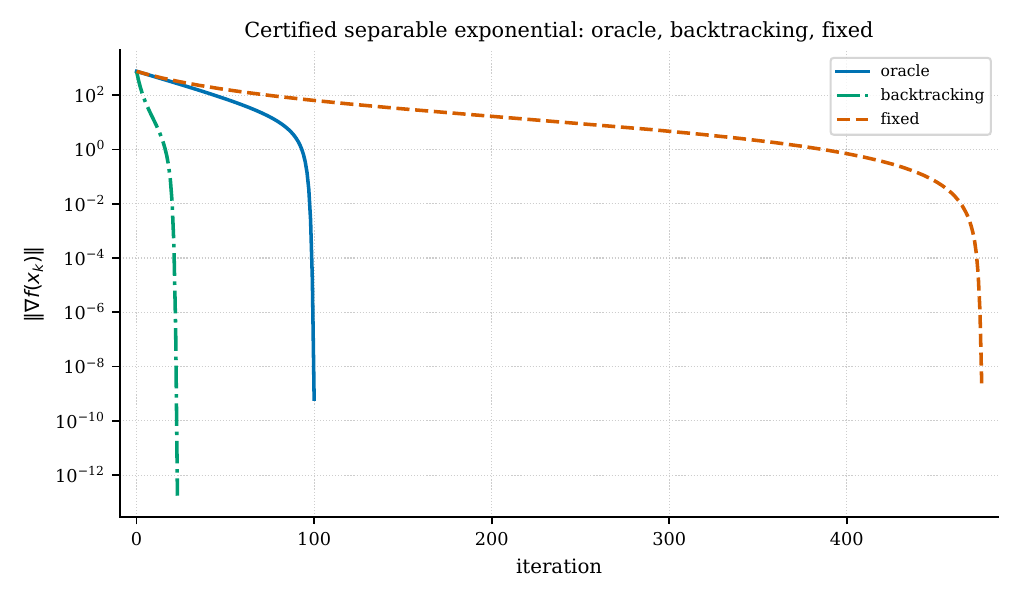}
  \caption{Certified separable exponential model, $d=200$, $x_0=4\cdot\mathbf{1}$. The backtracking rule tests only the function value and accepts the first trial at every step.}
  \label{fig:adaptive-backtracking-v6}
\end{figure}

\paragraph{Experiment 10. Oracle, value test and fixed coefficients.}
On the separable exponential model we compare the oracle coefficient, a backtracking rule based on the function value alone, and a conservative fixed coefficient (Figure~\ref{fig:adaptive-backtracking-v6}). With $\kappa_\star=5$, these runs take $100$, $23$ and $476$ steps, respectively. All $23$ trials in the second run accept $\widehat L_k=1$ immediately. The difference here measures the effect of using a smaller coefficient. This test neither exercises the doubling rule nor certifies the gradient condition in Assumption~\ref{ass:interface} (Appendix~\ref{app:numerics-extra}).

\begin{figure}[H]
  \centering
  \includegraphics[width=\linewidth]{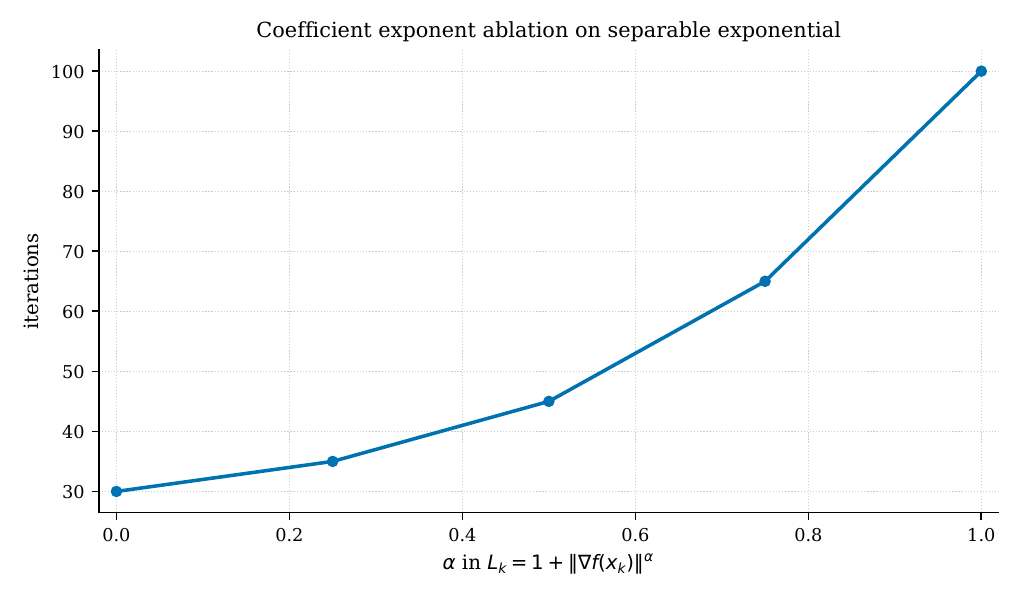}
  \caption{Coefficient exponent ablation on the separable exponential model, $d=200$, $x_0=4\cdot\mathbf{1}$.}
  \label{fig:alpha-ablation-counts-v6}
\end{figure}

\begin{figure}[H]
  \centering
  \includegraphics[width=\linewidth]{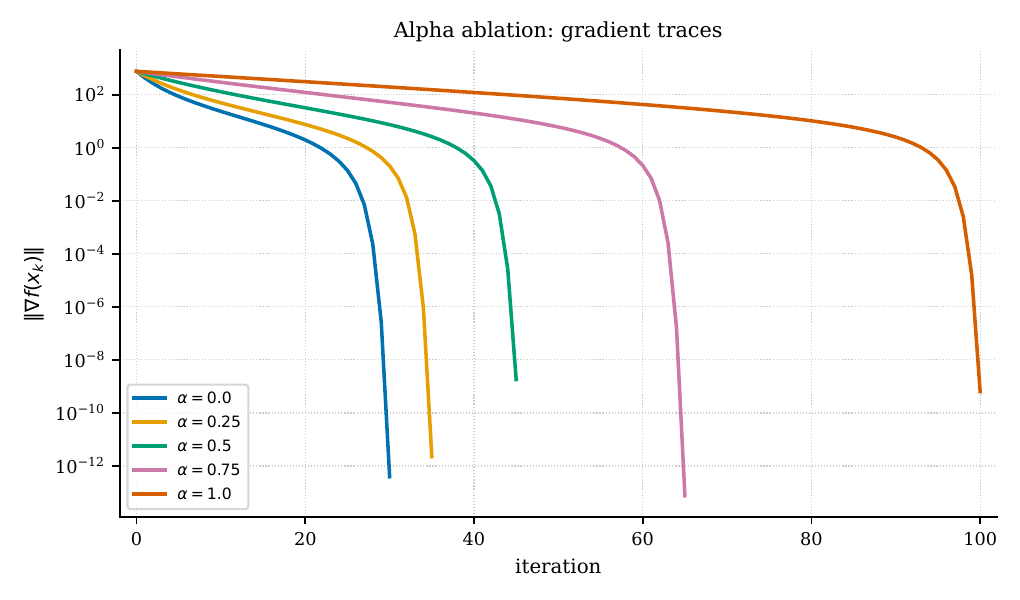}
  \caption{Representative gradient traces for
  $\alpha\in\{0,0.25,0.5,0.75,1\}$.}
  \label{fig:alpha-ablation-grad-v6}
\end{figure}

\paragraph{Experiment 11. Ablation over $\alpha$.}
We vary $L_k=1+\norm{\nabla f(x_k)}^\alpha$ on the same exponential objective. Figures~\ref{fig:alpha-ablation-counts-v6} and~\ref{fig:alpha-ablation-grad-v6} show counts and gradient traces. Changing $\alpha$ changes the strength of regularization. A single fixed objective and tolerance cannot identify a complexity exponent.

\begin{table}[H]
\centering
\small
\begin{tabular}{@{}llrr@{}}
\toprule
Experiment & variant & iterations & gradient norm $\gamma_k$ \\
\midrule
Adaptive coefficient & oracle local & 100 & $6.36\cdot10^{-10}$ \\
Adaptive coefficient & backtracking & 23 & $1.74\cdot10^{-13}$ \\
Adaptive coefficient & fixed & 476 & $2.42\cdot10^{-9}$ \\
Alpha ablation & $\alpha=0$ & 30 & $3.93\cdot10^{-13}$ \\
Alpha ablation & $\alpha=0.25$ & 35 & $2.25\cdot10^{-12}$ \\
Alpha ablation & $\alpha=0.5$ & 45 & $1.82\cdot10^{-9}$ \\
Alpha ablation & $\alpha=0.75$ & 65 & $7.55\cdot10^{-14}$ \\
Alpha ablation & $\alpha=1$ & 100 & $6.36\cdot10^{-10}$ \\
\bottomrule
\end{tabular}
\caption{First iterate with $\gamma_k\le10^{-8}$ on the separable exponential model with $d=200$, $x_0=4\cdot\mathbf{1}$ and $\kappa_\star=5$. The oracle and $\alpha=1$ use the same coefficient.}
\label{tab:experiments-v6}
\end{table}

\paragraph{Interpretation.}
The higher-order runs show that the model is numerically meaningful through at least order six. The two corridor families isolate and attain both stationarity exponents, while the convex diagnostics expose the predicted geometric and local phases. On the exponential models, the local coefficient decreases with the gradient norm while the fixed coefficient retains its initial value. The logistic and Rosenbrock tests use heuristic coefficients.

\section{Numerical details and reproducibility}
\subsection{Numerical experiment details}
\label{app:numerics}

All random seeds are fixed. In the corridor tests we set the construction parameter $\delta$ equal to the stopping tolerance $\varepsilon$ and write $N_\varepsilon=T_\varepsilon$. For small $|x|$ we compute $e^x-1$ without subtracting one from a rounded exponential and evaluate $e^x-x-1$ by its Taylor expansion. To display small values on logarithmic axes, we floor normalized gaps at $10^{-30}$, Rosenbrock gaps at $10^{-16}$, and the remaining gradient norms and logistic gaps at $10^{-14}$ in the plots only. Tables and stopping tests use the original values.

\subsection{Exact cubic step through the radial equation}
For the cubic model
\[
  m_k(h)=f(x_k)+\langle g_k,h\rangle+\frac12\langle H_kh,h\rangle+\frac{\sigma_k}{6}\norm{h}^3,
\]
the first-order condition is
\[
  g_k+H_kh+\frac{\sigma_k}{2}\norm{h}h=0.
\]
For $H_k\succeq 0$ the model is strictly convex. If $g_k=0$, take $h=0$ and $\lambda=0$. Otherwise $\lambda=(\sigma_k/2)\norm{h}>0$ gives
\[
  h(\lambda)=-(H_k+\lambda I)^{-1}g_k,
  \qquad
  \lambda=\frac{\sigma_k}{2}\norm{h(\lambda)}.
\]
The scalar function
\[
  F(\lambda)=\lambda-\frac{\sigma_k}{2}\norm{(H_k+\lambda I)^{-1}g_k}
\]
is strictly increasing for $\lambda>0$. In an orthonormal eigenbasis of $H_k$, with eigenvalues $d_i$ and gradient components $\widetilde g_i$, the squared norm equals $\sum_i\widetilde g_i^2/(d_i+\lambda)^2$, which strictly decreases. Since $F(0+)<0$ (possibly $-\infty$) and $F(+\infty)=+\infty$, the positive root is unique. We solve it by bisection. For diagonal exponential models, this requires only diagonal operations. For logistic regression, we use an eigenvalue decomposition of the Hessian at each step.

\subsection{High-dimensional separable exponential model}
The certified high-dimensional test is
\[
  f_d(x)=\sum_{i=1}^d(e^{x_i}-x_i-1),
  \qquad x_0=3\cdot\mathbf{1}.
\]
Then
\[
  \nabla f_d(x)_i=e^{x_i}-1,
  \qquad
  \nabla^2 f_d(x)=\operatorname{Diag}(e^{x_i}).
\]
For nonnegative monotone segments, the third derivative is controlled by
\[
  \max_i e^{x_i}\le 1+\norm{\nabla f_d(x)},
\]
so we use the AHGS coefficient $L_k=1+\norm{\nabla f_d(x_k)}$. The fixed baseline uses $L_{\rm fix}=1+\norm{\nabla f_d(x_0)}$. The regularization multiplier is the exact-interface optimizer $\kappa_\star=2p+1$ with $p=2$, hence $\kappa_\star=5$ and $\sigma_k=5L_k$ or $5L_{\rm fix}$.

\subsection{Anisotropic exponential model}
The anisotropic test is
\[
  f(x)=\sum_{i=1}^{100}\alpha_i(e^{\beta_i x_i}-\beta_i x_i-1),
\]
with fixed $\alpha_i\sim U[0.5,1.5]$ and $\beta_i\sim U[0.5,2]$. We use the PCG64 generator with seed $42$, drawing the $\beta_i$ first and then the $\alpha_i$. The local coefficient is
\[
  L_k=M_0+M_1\norm{\nabla f(x_k)},
  \qquad
  M_0=\max_i\alpha_i\beta_i^3,
  \quad
  M_1=\max_i\beta_i^2.
\]
We use $x_0=t\cdot\mathbf{1}$ for $t\in\{1,1.5,2,2.5,3\}$. The fixed baseline
uses $L_{\rm fix}=M_0+M_1\norm{\nabla f(x_0)}$ separately for each initial
scale.

\subsection{Exact one-dimensional higher-order comparison}\label{app:order-comparison}
For the exponential test problem $f(x)=e^x-x-1$, the derivatives are
\[
  f'(x)=e^x-1,
  \qquad
  f^{(q)}(x)=e^x,
  \quad q\ge2.
\]
For $x\ge0$, the affine coefficient $L_p(x)=1+|f'(x)|$ equals $e^x$. The order-$p$ model at $x_k$ is
\[
  \Omega_{k,p}(h)
  = f(x_k)+f'(x_k)h+
  \sum_{i=2}^{p}\frac{e^{x_k}}{i!}h^i
  +\frac{\kappa L_k}{(p+1)!}|h|^{p+1}.
\]
We run $p\in\{2,3,4,5,6\}$ from $x_0=5$ with the order-dependent choice $\kappa=\kappa_\star(p)=2p+1$. On each half-line, the derivative of $\Omega_{k,p}$ is a degree-$p$ polynomial. We evaluate the model at all real stationary points on the two half-lines and at the origin, then select a global minimizer. The stopping rule is $|f'(x_k)|\le10^{-10}$.

\subsection{Far-corridor scaling protocol}
\label{app:far-scaling-details}
For every $p\in\{2,3,4,5,6\}$ and $\varepsilon\in\{2^{-5},\ldots,2^{-15}\}$, we instantiate $\phi_{\varepsilon,p}$ from Proposition~\ref{prop:far-corridor}, use $\kappa=2p+1$, and solve every scalar model globally by the same polynomial-root procedure. We verify that
\[
  |\phi'_{\varepsilon,p}(x_k)|>\tau_p=\varepsilon/2
\]
at every pre-stopping iterate. All $55$ runs pass this check. We fit
\[
  \log N_\varepsilon
  =\widehat s_p\log(1/\varepsilon)+\widehat d_p
\]
on the five smallest tolerances. Table~\ref{tab:far-scaling-fits} reports the fitted exponent, the normalized count at $\varepsilon=2^{-15}$, and the asymptotic constant $1/(2h_p)$ from Proposition~\ref{prop:far-corridor}.

\begin{table}[H]
\centering
\small
\begin{tabular}{@{}ccccc@{}}
\toprule
order $p$ & exponent $\widehat s_p$ & $R^2$ & $\varepsilon N_\varepsilon$ & $1/(2h_p)$ \\
\midrule
2 & 0.9992 & 0.9999999 & 0.8840 & 0.8839 \\
3 & 0.9989 & 0.9999999 & 0.5671 & 0.5670 \\
4 & 0.9986 & 0.9999997 & 0.4138 & 0.4137 \\
5 & 0.9985 & 0.9999997 & 0.3243 & 0.3242 \\
6 & 0.9979 & 0.9999992 & 0.2659 & 0.2658 \\
\bottomrule
\end{tabular}
\caption{Empirical inverse-tolerance fits for exact steps on the smooth far-corridor families.}
\label{tab:far-scaling-fits}
\end{table}

\subsection{Near-corridor scaling protocol}
For every $p\in\{2,3,4,5,6\}$ and
$\varepsilon\in\{2^{-4},\ldots,2^{-11}\}$, we instantiate
$\psi_{\varepsilon,p}$ from Proposition~\ref{prop:near-corridor}. We check the near condition at every pre-stopping iterate, fit the exponent using the four smallest tolerances, and compare the normalized count with the predicted constant.

\begin{table}[H]
\centering
\small
\begin{tabular}{@{}ccccc@{}}
\toprule
$p$ & fitted exponent & predicted exponent & $R^2$ & relative constant error \\
\midrule
2 & 1.4979 & 1.5000 & 0.9999998 & $5.5\cdot10^{-4}$ \\
3 & 1.3302 & 1.3333 & 0.9999991 & $6.0\cdot10^{-4}$ \\
4 & 1.2460 & 1.2500 & 0.9999990 & $8.9\cdot10^{-4}$ \\
5 & 1.1949 & 1.2000 & 0.9999985 & $1.3\cdot10^{-3}$ \\
6 & 1.1587 & 1.1667 & 0.9999937 & $1.7\cdot10^{-3}$ \\
\bottomrule
\end{tabular}
\caption{Empirical near-regime fits and asymptotic-constant checks.}
\label{tab:near-scaling-fits}
\end{table}

\subsection{Convex phase protocol}\label{app:phase-protocol}
For the convex far-block test we run the certified objective
$f(x)=e^x-x-1$ from $x_0=10$ and fit $\log(f(x_k)-f^\star)$ over the
certified far prefix. The empirical geometric factors for $p=2,\ldots,6$ are
$0.606,0.433,0.349,0.252,0.192$, with all $R^2$ values above $0.994$.

The strongly convex near test uses $f(x)=x^2/2$, $x_0=20$,
$M_{p,0}=100$, and $M_{p,1}=1$, so every iterate is near. For the exact
model, the local optimality equation implies
\[
  \gamma_{k+1}
  =
  \frac{(2p+1)(M_{p,0}+\gamma_k)}{p!}
  (\gamma_k-\gamma_{k+1})^p.
\]
Consequently,
$\gamma_{k+1}/(K_p^{\mathrm{loc}}\gamma_k^p)\to1$ with
$K_p^{\mathrm{loc}}=(2p+1)M_{p,0}/p!$. The right panel of
Figure~\ref{fig:convex-phases-app} plots every step with $0<\gamma_k\le0.5$. To avoid cancellation, we solve for $u=|h_k|/\gamma_k$ by bisection on $[0,1]$ using
\[
  u+B_k u^p=1,\qquad
  B_k=\frac{(2p+1)(M_{p,0}+\gamma_k)\gamma_k^{p-1}}{p!},
  \qquad
  \gamma_{k+1}=\gamma_k B_k u^p .
\]
The left side is strictly increasing. As $\gamma_k\to0$, $B_k\to0$ and $u\to1$. The ratio equals $(1+\gamma_k/M_{p,0})u^p$ and differs from one by less than $2\cdot10^{-6}$ at the last recorded step of each order.

\subsection{H\"older-AHGS corridor protocol}
\label{app:holder-reproduction}
For each $p\in\{2,3,4\}$, $\nu\in\{0.25,0.5,0.75,1\}$, and
$\varepsilon\in\{2^{-5},\ldots,2^{-16}\}$, we construct the families in Proposition~\ref{prop:holder-corridors}. We bound the H\"older seminorm of the cutoff derivative by
\[
  [u]_{C^{0,\nu}}
  \le \operatorname{Lip}(u)^\nu(2\norm{u}_\infty)^{1-\nu},
  \qquad u=Q_p^{(p-1)},
\]
using $\min\{\operatorname{Lip}(u)t,2\norm{u}_\infty\}\le (\operatorname{Lip}(u)t)^\nu(2\norm{u}_\infty)^{1-\nu}$ for $t>0$. We choose the transition width from this certificate and verify the resulting bound relative to
$M_{p,0}$ numerically. On the constant-gradient corridor, the exact step is
available in closed form. In the transition, the derivative of the
noninteger-power model is sampled on both half-lines. We bisect detected sign changes and compare the candidate values with the value at zero. As an independent check for the tested $\nu$, substitute $h=\pm t^4$, $t\ge0$, into the stationarity condition. The Taylor terms have powers $4j$ for $0\le j<p$, and the regularizer contributes the integer power $4(p-1+\nu)$. Numerically enumerating the positive real roots on both sides and minimizing over these candidates and zero gives the same stopping counts in all $432$ runs. For each $(p,\nu)$ we test the near case at $\alpha=1$ and the far case at $\alpha=1/2,1$. Each least-squares fit uses the five smallest tolerances on log--log axes.

\begin{table}[H]
\centering
\small
\begin{tabular}{@{}ccccc@{}}
\toprule
$p$ & $\nu$ & near fit/theory & far $\alpha=1/2$ fit/theory
& far $\alpha=1$ fit/theory \\
\midrule
2 & 0.25 & 1.7999/1.8000 & 1.4000/1.4000 & 0.9992/1.0000 \\
2 & 0.50 & 1.6666/1.6667 & 1.3333/1.3333 & 0.9994/1.0000 \\
2 & 0.75 & 1.5713/1.5714 & 1.2857/1.2857 & 0.9994/1.0000 \\
2 & 1.00 & 1.4999/1.5000 & 1.2499/1.2500 & 0.9996/1.0000 \\
3 & 0.25 & 1.4444/1.4444 & 1.2221/1.2222 & 0.9993/1.0000 \\
3 & 0.50 & 1.3999/1.4000 & 1.1999/1.2000 & 0.9993/1.0000 \\
3 & 0.75 & 1.3636/1.3636 & 1.1817/1.1818 & 0.9994/1.0000 \\
3 & 1.00 & 1.3333/1.3333 & 1.1665/1.1667 & 0.9994/1.0000 \\
4 & 0.25 & 1.3076/1.3077 & 1.1537/1.1538 & 0.9992/1.0000 \\
4 & 0.50 & 1.2856/1.2857 & 1.1426/1.1429 & 0.9993/1.0000 \\
4 & 0.75 & 1.2666/1.2667 & 1.1331/1.1333 & 0.9993/1.0000 \\
4 & 1.00 & 1.2499/1.2500 & 1.1248/1.1250 & 0.9993/1.0000 \\
\bottomrule
\end{tabular}
\caption{Certified H\"older corridor exponents. All $432$ runs pass the
regime and H\"older-seminorm checks. Every fit has $R^2>0.9999998$.}
\label{tab:holder-fits}
\end{table}

\subsection{Synthetic logistic regression stress test}
The logistic objective is
\[
  f(w)=\frac1n\sum_{i=1}^n\log(1+\exp(-y_i a_i^\top w))+\frac{\lambda}{2}\norm{w}^2,
\]
with $n=600$, $d=60$, $\lambda=10^{-3}$, $a_i\sim\mathcal N(0,I_d/d)$ and $w_{\rm true}\sim\mathcal N(0,I_d)$ sampled independently. We generate $y_i\in\{-1,1\}$ with probability $(1+\exp(-a_i^\top w_{\rm true}))^{-1}$ of a positive label, using seeds $\{3,5,7,11,13\}$. From $w_0=0$ we halve the step from one until the new value is at most the current value plus $10^{-14}$. The local run uses
$L_k=0.1+20\norm{\nabla f(w_k)}$, while the fixed run uses this value at
initialization. Since this experiment is not used as an AHGS-certified theorem
instance, the coefficient should be interpreted as an adaptive regularization
heuristic. The cubic model uses $\kappa=5$, the optimized exact-interface
multiplier for $p=2$.

\subsection{Rosenbrock cubic model}
For Rosenbrock, we use
\[
  f(x_1,x_2)=(1-x_1)^2+100(x_2-x_1^2)^2,
\]
with initializations $(-1.2,1)$ and $(-3,-4)$. The local run uses
$L_k=10+\norm{\nabla f(x_k)}$ and the fixed run uses $L_{\rm fix}=500$.
Both cubic variants use $\kappa=5$. We solve each cubic model approximately by BFGS initialized at zero, with gradient tolerance $10^{-10}$ and a limit of $500$ inner iterations. Damped Newton shifts the smallest eigenvalue to at least $10^{-3}$. All four methods use an Armijo test with parameter $10^{-4}$ and halve the step from one. The outer limit is $300$ steps or $\gamma_k<10^{-9}$. Table~\ref{tab:experiments-v3} reports the first crossing of $10^{-6}$ within these traces.

\subsection{Limitations of the numerical section}
The experiments are intentionally synthetic. Their role is to isolate the phase mechanism and the effect of replacing a fixed conservative coefficient by an anchored coefficient. The far-corridor test is a tolerance-indexed worst-case family and should not be interpreted as the trajectory of one fixed objective as $\varepsilon\to0$. Conversely, the certified exponential objective is one fixed problem and converges faster than the worst-case $O(1/\varepsilon)$ guarantee. The logistic and Rosenbrock experiments are included for intuition only and should not be read as evidence that arbitrary machine-learning losses satisfy AHGS globally.

\subsection{Adaptive coefficient and alpha-ablation experiments}
\label{app:numerics-extra}
In the adaptive-coefficient experiment, the certified separable exponential model is run in dimension $d=200$ from $x_0=4\cdot\mathbf{1}$. The oracle local run uses $L_k=1+\norm{\nabla f(x_k)}$, the fixed run uses $L_{\rm fix}=1+\norm{\nabla f(x_0)}$, and the backtracking run accepts the first coefficient $\widehat L_k$ satisfying
\[
  f(x_k+h_k)\le T_2(x_k;h_k)+\frac{\widehat L_k}{6}\norm{h_k}^3.
\]
We start at $\widehat L_0=1$, allow slack $10^{-12}$, double after rejection and initialize the next trial at $\max\{1,0.8\widehat L_k\}$. Every step has nonpositive components since the gradient is nonnegative and the shifted Hessian is positive diagonal. We enforce $x_k+h_k\ge0$ coordinatewise. Each exponential has positive third derivative, so the third-order remainder in a nonpositive direction is nonpositive. Thus $f(x_k+h_k)\le T_2(x_k;h_k)$, explaining why no doubling occurs. This argument gives no corresponding bound on the gradient remainder. All runs in this subsection use $\kappa=5$ and stop at $\gamma_k\le10^{-8}$.

For the $\alpha$-ablation, the same problem is solved with coefficients
\[
  L_k=1+\norm{\nabla f(x_k)}^\alpha,
  \qquad \alpha\in\{0,0.25,0.5,0.75,1\}.
\]
Here $\alpha=0$ fixes $L_k=2$, and $\alpha=1$ gives the certified affine coefficient on the monotone positive segments. For $\alpha<1$ we use these coefficients as a sensitivity test without assuming the corresponding AHGS certificate. The dependence of the far exponent on $\alpha$ is tested separately in Appendix~\ref{app:holder-reproduction}.

\end{document}